\documentclass[11pt,a4paper]{article}
\usepackage[margin=28mm]{geometry}
\usepackage[T1]{fontenc}
\usepackage{lmodern}
\usepackage{amsmath,amssymb,mathtools,amsthm}
\usepackage[hidelinks,bookmarksnumbered]{hyperref}
\hypersetup{
  pdftitle={Compactness and bi-Lipschitz stability of Alexandrov spaces},
  pdfauthor={Nina Lebedeva}
}

\newtheorem{theorem}{Theorem}
\newtheorem{lemma}[theorem]{Lemma}
\newtheorem*{theoremA}{Theorem A}
\newtheorem*{theoremB}{Theorem B}
\newtheorem*{theoremprime}{Theorem $1'$}
\newtheorem*{relative}{Relative approximation}
\newtheorem*{spectral}{Spectral convergence theorem}
\newtheorem{corollary}{Corollary}
\newtheorem*{corollaryunnumbered}{Corollary}
\newtheorem*{observation}{Observation}
\newtheorem{nettheorem}{Theorem}[section]
\newtheorem{netlemma}[nettheorem]{Lemma}
\newtheorem*{lemmaA}{Lemma A}

\newcommand{\Dom}{\operatorname{Dom}}
\newcommand{\im}{\operatorname{im}}
\newcommand{\R}{\mathbb R}
\newcommand{\Lip}{\operatorname{Lip}}

\newcommand{\vol}{\operatorname{vol}}

\newcommand{\diam}{\operatorname{diam}}
\newcommand{\pair}[2]{\langle #1,#2\rangle}
\newcommand{\Z}{\mathbb Z}
\newcommand{\id}{\mathrm{id}}
\newcommand{\BL}{\operatorname{bilip}}

\newcommand{\dist}{\operatorname{dist}}

\newcommand{\bB}{\overline B}

\title{Compactness and bi-Lipschitz stability\\of Alexandrov spaces}
\author{Nina Lebedeva}
\date{}

\begin{document}
\maketitle

\begin{abstract}
We prove Perelman's bi-Lipschitz stability conjecture for Alexandrov spaces.
Every sufficiently accurate $\delta$-approximation lies within $C\delta$ of an $L$-bi-Lipschitz homeomorphism.
The constants and the threshold for $\delta$ are uniform for complete connected $n$-dimensional spaces with curvature $\ge\kappa$ and unit ball volumes $\ge v>0$.

Consider a sequence of compact $n$-dimensional Alexandrov spaces of curvature $\ge\kappa$, $n\ge2$, converging without collapse in the Gromov--Hausdorff sense.
One can choose bi-Lipschitz identifications with the limit so that the metric tensors converge strongly in every $L^p$, $1\le p<\infty$, and the volume measures converge in total variation.
For closed Riemannian manifolds, the $j$-th positive eigenvalue of the Hodge Laplacian in each degree converges to the corresponding eigenvalue on the limit, counting multiplicities. This answers a question of Lott.

We also prove Fujioka's conjecture. If an Alexandrov space has no nonempty proper extremal subsets, all its iterated spaces of directions are homeomorphic to spheres.

For $n\ge2$, every bi-Lipschitz map from a separated net $S\subset\R^n$ into $\R^n$ extends to a bi-Lipschitz homeomorphism of $\R^n$ onto itself. This answers a question of Alestalo, Trotsenko, and V\"ais\"al\"a (2003).
\end{abstract}

\section{Introduction}

By Perelman's stability theorem \cite{Pe,K}, a compact Alexandrov space $X$ is homeomorphic to any Alexandrov space $Y$ of the same dimension and with the same lower curvature bound, provided $Y$ is sufficiently close to $X$ in the Gromov--Hausdorff sense.
Perelman reported that he had also proved a bi-Lipschitz version of the theorem (see \cite[p.~104]{K}).
Honda and Mondino \cite[Theorem~5.8]{HM} proved bi-Lipschitz stability for sequences of smooth closed surfaces.
Mitsuishi and Yamaguchi \cite{MY} proved Lipschitz homotopy stability for compact Alexandrov spaces under noncollapsing convergence, and Fujioka, Mitsuishi, and Yamaguchi \cite{FMY} proved a quantitative version.

Write $\mathcal A^n_\kappa$ for the class of compact $n$-dimensional Alexandrov spaces of curvature $\ge\kappa$. Set
\[
 \mathcal K(n,\kappa,D,v)=
 \{X\in\mathcal A^n_\kappa:\ \diam X\le D,\ \vol X\ge v\},\qquad D,v>0.
\]
For an embedding $f$, write $\BL f=\max\{\Lip f,\Lip f^{-1}\}$.

Our main theorem strengthens Perelman's bi-Lipschitz stability conjecture as stated by Honda and Mondino \cite[Conjecture~5.6]{HM} (see also \cite[Conjecture~1.10]{EB}).

\pdfbookmark[2]{Theorem 1. Bi-Lipschitz stability}{stab}
\begin{theorem}
For every $A\in\mathcal A^n_\kappa$ there are constants $L_A,C_A<\infty$ and $\delta_A>0$ with the following property.
If $Y\in\mathcal A^n_\kappa$ and $\theta:A\to Y$ is a $\delta$-approximation, $0<\delta<\delta_A$, then there is a homeomorphism $P:A\to Y$ such that
\[
             \BL P\le L_A,\qquad d_\infty(P,\theta)\le C_A\delta .
\]
For $A,Y\in\mathcal K(n,\kappa,D,v)$ all three constants can be chosen uniformly.
\end{theorem}

\smallskip\noindent\emph{Compactness.}
Every sequence in $\mathcal K(n,\kappa,D,v)$ has a subsequence converging in the Gromov--Hausdorff sense to a space in the same class. The corresponding volume measures converge weakly \cite[\S\S\,8--10]{BGP}.

Suppose $X_i\to X$ in this class, with $n\ge2$. Fix arbitrary $\delta_i$-approximations $\theta_i\colon X\to X_i$ with $\delta_i\to0$.
By Theorem~1, for all sufficiently large $i$ there are homeomorphisms $F_i\colon X\to X_i$ with uniformly bounded bi-Lipschitz constants.
Can we choose $F_i$ so that these constants tend to one?

If $X$ is a square and $X_i$ is the same square with rounded corners, then $\BL F_i\ge\sqrt2$ for every choice of $F_i$, no matter how small the rounding radius (see \S\,11.5).
On sets of nearly full volume we can arrange for the constants to tend to one.

\begin{theoremA}[Compactness]
We can choose homeomorphisms $F_i$ and open sets $U_i\subset X$ so that both estimates of Theorem~1 hold for the prescribed $\theta_i$ and
\[
  \BL(F_i|_{U_i})\longrightarrow1,\qquad
  \vol(X\setminus U_i)\longrightarrow0.
\]
\end{theoremA}
These estimates and the uniform bi-Lipschitz bound on $X$ imply that, under these identifications, the volume measures converge in total variation and the metric tensors converge strongly in every $L^p$, $1\le p<\infty$.
We give the full statement and proof of Theorem~A in \S\,11.5. In \S\,12.4 we apply it to Lott's question on spectral convergence for differential forms.

In Theorem~$1'$ (\S\,11) we consider complete connected $n$-dimensional Alexandrov spaces $X,Y$ of curvature $\ge\kappa$. We assume that every unit ball in either space has volume at least $v>0$.
For a map $\theta\colon X\to Y$ with $\delta$-dense image it suffices to require, for some fixed $H\ge1$, that
\[
 H^{-1}d_X(x,y)-\delta\le d_Y(\theta x,\theta y)
                              \le H d_X(x,y)+\delta .
\]
Both estimates of Theorem~1 hold with constants and a threshold for $\delta$ depending only on $n,\kappa,v,H$.
When $H=1$, these inequalities and the $\delta$-density of the image define a $\delta$-approximation.
In this case a relative version of the theorem allows us to match distance coordinates on most of the space.

Suppose closed Riemannian manifolds $M_i^n$ with a common lower bound on sectional curvature converge without collapse in the Gromov--Hausdorff sense.
Ge, Qian, and Tuschmann \cite{GQT} proved that $M_i$ and $M_j$ are piecewise linearly homeomorphic for all sufficiently large $i,j$.
For $n\le6$ they proved differentiable stability, and for $n\ge7$ they obtained a diffeomorphism away from an exceptional set of codimension at least seven. See also the examples in \cite{GQTT}.
A homeomorphism that is piecewise linear with respect to smooth triangulations is bi-Lipschitz, with a constant depending on the triangulations.
In Theorem~1 the constant is uniform along the sequence, and one of the spaces can be the limit itself.

In 2003, Alestalo, Trotsenko, and V\"ais\"al\"a \cite[\S\,4.4(ii)]{ATV} asked whether, for $n\ge2$, every bi-Lipschitz map $\Z^n\to\R^n$ extends to all of $\R^n$ with control of the bi-Lipschitz constant.
They asked the same question for an arbitrary separated net in place of $\Z^n$.
Dymond and Kalu\v za solved both problems in the plane \cite{DKP} and proved their equivalence in every dimension \cite[Theorem~1.1]{DK}.
In \S\,\ref{sec:nets} we construct an extension from an arbitrary separated net $S\subset\R^n$ for every $n\ge2$.
For an $r$-separated $R$-net, our bound on the bi-Lipschitz constant of the extension is polynomial in $R/r$ for fixed dimension and fixed bi-Lipschitz constant of the original map.

To prove Theorem~1 we need, at each point, a bi-Lipschitz chart whose image contains a ball of fixed radius about that point.
The bi-Lipschitz constants must be uniform, and the chart domains must come from a finite list.
We describe the models for these charts and state the local theorem before \hyperref[sec:proof-outline]{outlining the proof in \S\,\ref*{sec:proof-outline}}.

\subsection{Conical models}

Each model is a product of a Euclidean space and a cone.
The cone coordinate of the marked point need not be the vertex.

Let $P$ be compact and nonempty. Rescale its metric if necessary so that $\diam P\le2$.
The cone $C(P)$ is $[0,\infty)\times P$ with $\{0\}\times P$ collapsed to the vertex $o_C$. Its metric is
\[
 d_C((r,z),(t,w))=|r-t|+\min\{r,t\}d_P(z,w).
\]
The diameter bound ensures the triangle inequality even when the intermediate radius is smaller than the other two.
Radial dilations are exact homotheties.
Write $C_b(P)$ and $C_{<b}(P)$ for the parts of the cone where the radius is at most $b$ and strictly less than $b$, respectively.
We take $C(\varnothing)$ to be a point.

We use models of finite depth. At depth zero these are Euclidean spaces, including a point.
Models of higher depth have the form $\R^a\times C(P)$, where $P$ is a possibly disconnected compact metric space locally bi-Lipschitz equivalent to open subsets of models of smaller depth.
We use the sum or the maximum metric on products and take $\max\{|x|,r\}$ as the radius in a block.
We allow open rectangular blocks in the Euclidean factor and open truncated cones in the cone factor.
On the Euclidean factor we may use the maximum norm with fixed coordinate weights.
Away from the vertex of the cone we can pass to the product of an interval and a chart in $P$.
Repeating this construction gives a chart centered at any prescribed point.
In such a chart the point corresponds to $(0,o_C)$, where $o_C$ is the cone vertex.
The size and bi-Lipschitz constant of the chart may depend on the point.

Such spaces are locally path connected.
Every compact space in this class has finitely many components, and on each component the original metric is bi-Lipschitz equivalent to the induced length metric.
Indeed, suppose this holds for $P$.
In a block, first travel radially and then along the link at the smaller radius.
For points over different components of the link, go through the vertex, using the positive distance between the components.
Thus any two points in the block can be joined in it by a path of length at most a constant times their distance.
On a connected compact space, a finite cover by such blocks suffices to handle pairs at distance at least the Lebesgue number of the cover.

\subsection{The local theorem}

For Theorem~1 we need only the case $k=0$ of the following theorem.
For the induction we prescribe $k$ concave functions as the first $k$ coordinates.

\begin{theorem}
Let $M$ be a complete $n$-dimensional Alexandrov space of curvature at least $-1$, $n\ge2$, and suppose that $\vol B_1(o)\ge v>0$.
Fix $0\le k\le n$, $m=n-k$, $H>0$, and $\eta>0$.
Let $F=(f_1,\ldots,f_k)$ be a system of concave functions on $B_4(o)$ such that $F(o)=0$ and
\[
 \Lip f_i\le H,\qquad d_xf_i(\nabla_x f_j)\le-\eta\quad (i\ne j),\qquad
 \exists\,z\in B_1(o)\quad\forall i\quad f_i(z)\ge\eta.                \tag{1}
\]
The middle inequality is required at every point for every ordered pair of distinct indices.
If $M$ has boundary, we also require the functions to be locally semiconcave after composition with the folding map from the double.
For $k=0$ the system is empty and all the data in the conclusion depend only on $n,v$.

There are positive numbers $b,d$, a constant $L$, and a finite list of pairs $(V,K)$, all depending only on $n,v,H,\eta$.
Here $V$ is a bounded open block in a model of depth at most $m$, and $K\subset V$ is compact.
For some such pair and some $w\in K$ there is an open embedding
\[
 \begin{gathered}
 \Phi:(-d,d)^k\times V\longrightarrow M,\qquad
 \Phi(0,w)=o,\qquad F\Phi(s,u)=s,\\
 \BL\Phi\le L,\qquad B_b(o)\subset\operatorname{Im}\Phi .
 \end{gathered}                                                    \tag{2}
\]
The image carries the ambient metric. For $m=0$ we take $V$ to be a point.
\end{theorem}

In (2) the marked point $w$ may vary in the compact set $K$.
Requiring the chart to be centered at $o$ with the same uniform bounds would be a stronger assertion.

By Theorem~2, each point has a neighborhood bi-Lipschitz equivalent to a neighborhood of the vertex of its tangent cone (see \S\,12.2).
In their work on the Plateau problem in compact Alexandrov spaces, Mese and Zulkowski \cite{MZ} assumed that the space was locally bi-Lipschitz conical.
Lytchak and Wenger \cite[Theorem~1.1]{LW} later dispensed with this assumption in their existence theorem for area-minimizing discs.

In \S\S\,12--13 we also use the case $k=1$ to recognize extremal subsets and settle the question on iterated spaces of directions \cite[Conjecture~1.3]{F}.

\subsection{Outline of the proof}\label{sec:proof-outline}

We first explain how the local charts give Theorem~1 (\S\,11).
We argue by contradiction and rescale the spaces so that the additive error tends to zero.
Since the list of models is finite, we can pass to a subsequence on which the models for the source and target charts are fixed.
In these coordinates a further subsequence of the approximations converges locally to a bi-Lipschitz map.
Transferring the limit map back to the original spaces gives bi-Lipschitz embeddings on small balls, uniformly close to the given approximations.
Using the deformation lemma from the appendix, we adjust the embeddings to agree on overlaps and glue them in a bounded number of steps.

We now turn to the proof of Theorem~2 (\S\S\,6--10).
Kapovitch \cite[Remark~7.10]{K} singled out two difficulties, the deformation of homeomorphisms and a metric version of the local fibration theorem.
We use a deformation on the models of \S\,1.1 and construct local products for a suitably chosen family of functions.
Following Perelman's induction \cite[\S\S\,5--7]{K}, we descend from $k=n$ to $k=0$.
We add a concave height function $h$ to the system $F$.
On the slice $F=s$, let $r$ be the drop in height from the maximum.
The main difficulty is to pass from the level $R$ to an arbitrarily small positive level $r$ without accumulating distortion.
Only a bounded number of steps may increase the bi-Lipschitz constant by a fixed factor, regardless of $R/r$.

In \S\,7 the difference between the sum of the maxima and the maximum of the sum gives a Lipschitz function $q(s)$.
For $r\ge q(s)$, $r>0$, induction gives product charts at scale $r$ that preserve $(s,r)$.
For $r\le q(s)$, $q(s)>0$, we replace the additional function and obtain charts at scale $q(s)$ that preserve $s$.
When $r=q(s)=0$, only one point remains.

All positive level sets are bi-Lipschitz equivalent (\S\,7.3).
For $r\ge q(s)$, $r>0$, after dividing distances by $r$ we can parametrize them by a single compact model $P$ of smaller depth with a uniform bi-Lipschitz bound (\S\,8.1).
When $q(s)>0$, we fill the inner region with the cone over $P$ using one annulus and its homothetic copies (\S\,8).

To control the distortion, we construct a bounded monotone function of a marked ball.
It gives Lipschitz transition heights
\[
           R=b_0(s,r)\ge b_1(s,r)\ge\cdots\ge b_N(s,r)=r           \tag{3}
\]
where $N$ is independent of $R/r$.
On a long step, radial contraction nearly preserves the normalized distances and the markings.
A distance-nonincreasing extension of a map defined on three points allows us to compare neighboring fibers even when their centers move.
We can then replace the resulting local parametrizations by a compatible family.
We prove the required deformation lemma in the appendix, following Siebenmann and Sullivan \cite{SS,Su}.
We need a displacement threshold independent of the bi-Lipschitz constants of the original maps.
For related results on Lipschitz deformations and gluing, see Alattar \cite{Al}.

In \S\S\,11.4--11.5 we prove a relative version of Theorem~$1'$ and use it to prove Theorem~A on compactness.
In \S\S\,11.6--11.9 we obtain bounds on the spectrum of the Hodge Laplacian, prove that finitely many global models suffice for spaces of nonnegative curvature with Euclidean volume growth, and give applications to inner parallel sets and nets.

In \S\,\ref{sec:nets} we solve the extension problem for nets independently of the stability theorem.
Given a bi-Lipschitz map \mbox{$f:S\to\R^n$}, we apply the gluing argument of \S\,11 in Euclidean space to obtain a bi-Lipschitz homeomorphism $P:\R^n\to\R^n$ such that
\[
             \sup_{s\in S}|P(s)-f(s)|<\infty .
\]
For $n\ge2$, a single bi-Lipschitz homeomorphism can then carry every point~$P(s)$ to~$f(s)$.

\section{Replacing a parametrization}

Let $P$ be a compact space as in \S\,1.1.
First consider a single coordinate block in a homogeneous model.
Normalize its radius to one.
Use the maximum metric on the product, so that the distance to the center is the radius $|y|$.
For a self-homeomorphism $a$ of the closed block that fixes its radial boundary pointwise, set
\[
 A_\lambda(a)(y)=
 \begin{cases}
    \lambda a(y/\lambda),& |y|\le\lambda,\quad 0<\lambda\le1,\\
    y,&\text{otherwise}.
 \end{cases}                                                     \tag{4}
\]
The same formula with $a^{-1}$ gives the inverse.
On the smaller block, both metric bounds follow from homogeneity.
For $|y|\le\lambda<|y'|$, take the point of radius $\lambda$ on the ray through $y'$.
Its distance to $y'$ is at most $d(y,y')$.
Applying the upper bound also to the inverse gives both bounds for points on opposite sides of the boundary.

For $|y|\le\lambda\le\mu$ and $\lambda>0$, the distance between the values at the two parameters is at most
\[
          \lambda\Lip(a)|y|(1/\lambda-1/\mu)+\mu-\lambda .
\]
For $\lambda<|y|\le\mu$, compare the value at $\mu$ with the value at $|y|$, which is $y$.
For $\lambda=|y|=0$, the bound is immediate.
Varying $a$ changes the value by at most $\lambda d_\infty(a,a')$.
In particular, the displacement does not increase.

\smallskip\noindent\emph{Weighted replacement.}
Let $I\subset\R^d$ be an arbitrary set, and let $h_x,k_x$ be two families of self-homeomorphisms of $P$ indexed by $x\in I$.
Assume that the maps are uniformly bi-Lipschitz and that the two families are Lipschitz in $x$ with respect to $d_\infty$, with a common constant.
Suppose $d_\infty(h_x,k_x)\le e$.
If $e<e_P$, then for every Lipschitz function $\lambda:I\to[0,1]$ there is a family $f_x$ of self-homeomorphisms, with constants depending only on those of the given families and on $\Lip\lambda$, such that
\[
\begin{gathered}
 f_x=h_x\ \ (\lambda(x)=0),\qquad f_x=k_x\ \ (\lambda(x)=1),\\
 d_\infty(f_x,h_x)\le C_P e,\qquad
 d_\infty(f_x,h_x)\le C\lambda(x),\quad
 d_\infty(f_x,k_x)\le C(1-\lambda(x)).
\end{gathered}                                                    \tag{5}
\]
Here $e_P,C_P$ depend only on the model.
If $P=C_1(J)$ and both maps fix the base pointwise, we may take $A_{\lambda(x)}(k_xh_x^{-1})h_x$ without any smallness assumption.
The base then remains fixed pointwise and $C_P=1$.

\begin{proof}[Construction]
We use the same local correction as in \S\,5.1.
Cover $P$ by the interiors of finitely many compact sets $K_i$, $1\le i\le m$, lying strictly inside coordinate blocks.
Start with $h^0=h$.
At step $i$, apply Lemma~A of the appendix in the space $P$ to the restriction of $k_x(h^{i-1}_x)^{-1}$ to the interior of the block containing $K_i$.
Leave a neighborhood of the union of the previous compact sets fixed, since the transition map is already the identity on a fixed neighborhood of this union.
This gives a correction $a_{i,x}$ supported inside the block, and we set $h^i_x=a_{i,x}h^{i-1}_x$.
On a fixed neighborhood $V_i$ of $K_i$ we have $a_{i,x}=k_x(h^{i-1}_x)^{-1}$.
Thus the new transition map $k_x(h^i_x)^{-1}$ is the identity on $a_{i,x}(V_i)$.
This set contains a smaller fixed neighborhood of $K_i$ because the displacement of $a_{i,x}^{-1}$ equals that of $a_{i,x}$ and can be made smaller than the gap between the two neighborhoods.
The condition on preserving fixed points also ensures that the maps still agree on a fixed neighborhood of the previous compact sets.
Hence $h^m_x=k_x$.

The displacement of the transition map in $P$ is $d_\infty(k_x,h^{i-1}_x)$.
By Lemma~A, it increases by a factor of at most $1+C_i$ at step $i$.
Thus we can choose the threshold $e_P$ and the displacement bound $C_P e$ for all corrections independently of the bi-Lipschitz constants of the original maps.
Inversion preserves Lipschitz dependence on the parameters by the inequality $d_\infty(a^{-1},b^{-1})\le\Lip(a^{-1})d_\infty(a,b)$.

Once we have constructed all the corrections, replace each by $A_{\lambda(x)}(a_{i,x})$ in its block and extend it by the identity.
Apply them to $h_x$ in the same order.
Their supports remain in fixed compact subsets of the charts.
By (4) and the fixed bounds for the charts, each correction moves points by at most $C_P e$.
Summing gives the displacement bound.
The Lipschitz bounds follow by finite composition, including the bound in the weight when we treat it as a free parameter for fixed $x$.
Comparison with the values at weights zero and one gives the last two estimates in (5).
\end{proof}

\section{Gluing nearby parametrizations}

\subsection{Coloring the cover}
Let $D\subset\R^d$ be an arbitrary set and $r:D\to(0,\infty)$ a Lipschitz function.
The mesh of the cover near $x$ will be $\rho r(x)$, where $\rho>0$ can be arbitrarily small.
The number of successive gluing operations must depend only on $d$.

Take a maximal family of pairwise disjoint open balls in $\R^d$ with centers $x_i\in D$ and radii $l_i=\rho r(x_i)$.
If $100\rho\Lip r<1$, the radii of two balls whose tenfold enlargements meet differ by a factor of less than two.
Thus the closed threefold enlargements cover $D$, and a packing estimate allows us to color the closed tenfold enlargements with $N=N(d)$ colors so that balls of the same color are disjoint.
Indeed, the intersection graph has bounded degree and the family is countable.
Let $\chi_i$ be one on the threefold enlargement, zero outside the fourfold enlargement, and linear in the radius in between.
Let $w_j$ be the maximum of zero and the functions of color $j$.
For $|x-x'|\le \rho r(x)/10$ we have
\[
 |w_j(x)-w_j(x')|\le C |x-x'|/(\rho r(x)),\qquad \max_j w_j(x)=1 .
\]
If a color has positive weight at both points of such a pair, the same ball determines both weights.

\subsection{Base and fiber scales}
Suppose we are given fibers $Y_x$, $x\in D$, in a common metric space $M$ and a Lipschitz function $u(x)\ge r(x)$ specifying the size of the fiber.
Different parameters may correspond to the same fiber.
We call a family of parametrizations $f_x:P\to Y_x$ \emph{controlled} if each map is a homeomorphism onto the entire fiber and, for some common $L,c>0$,
\[
 \begin{gathered}
 \BL\big(f_x:P\to (Y_x,d_M/u(x))\big)\le L,\\
 \sup_z d_M(f_x z,f_{x'} z)\le L u(x)\frac{|x-x'|}{r(x)}
 \quad (|x-x'|\le c r(x)).
 \end{gathered} \tag{6}
\]
Here and below, $P$ is fixed or chosen from a finite list.
The common constants in (6) may change.
On the intersection of each fivefold enlargement with $D$, the scales $r,u$ are comparable to their values at the center if $\rho$ is sufficiently small.
Later we will use local products over $(s,t)$ near $(s_0,t_0)$ with the metric
\[
             |s-s'|+|t-t'|+t_0 d_P(z,z')                         \tag{7}
\]
and the ambient metric on the image.
After a Lipschitz substitution $x\mapsto(s(x),u(x))$ with $u(x)$ comparable to $t_0$, the first bound in (6) follows by restriction to a fiber and the second from the upper bound for (7) at fixed $z$.

\begin{lemma}
For each $x$, let $a_x:P\to M$ be an arbitrary map. Suppose that on each fivefold enlargement we have a family $f^i_x$ satisfying the common bounds (6) and
\[
                    \sup_z d_M(f^i_x z,a_x z)\le\eta u(x).
\]
On each such ball we also have auxiliary parametrizations $T^i_x:P\to Y_x$ satisfying the common bounds (6), with bi-Lipschitz constant at most $L_0$ on each fiber.
Then for sufficiently small $\eta$ there is a controlled family on all of $D$.
The threshold for $\eta$ depends only on $P,d,L_0$, while the resulting bounds may also depend on $\rho$ and the bounds for the original families $f^i$.

If $P=C_1(J)$ and all $f^i_x,T^i_x$ at a given $x$ agree on the base, we may drop the assumption of closeness to $a_x$, and agreement on the base is preserved.
\end{lemma}

\begin{proof}
Set $m_j=\max_{i\le j}w_i$ and $D_j=\{m_j\ge j/(N+1)\}$.
On $D_1$ take the charts of the first color.
Suppose we have already defined the family $f$ on $D_{j-1}$.
Set $v=m_{j-1}$ and $a=(j-1)/(N+1)$.
On $D_j$ use the weight
\[
               \lambda=\frac{(w_j-a)_+}{(w_j-a)_++(v-a)_+}.
\]
The denominator is at least $1/(N+1)$.
For $\lambda=0$ keep $f$, and for $\lambda=1$ take the chart $g$ of color $j$.
At intermediate values both charts are defined.
In the coordinates $T$ of color $j$, apply (5) to $h=T^{-1}f$, $k=T^{-1}g$ with weight $\lambda$, then compose with $T$.

If the previous error relative to $a_x$ is at most $e\,u(x)$, then $d_\infty(k,h)\le L_0(e+\eta)$.
The new error in the same units is at most $\max(e,\eta)+C_P L_0^2(e+\eta)$.
Set $B=1+2C_P L_0^2$. If $e\ge\eta$, the new error is at most $Be$.
Thus if $2L_0 B^{N-1}\eta<e_P$, the replacement (5) is admissible for all $N$ colors, independently of the fiberwise bounds for $f,g$.
In the cone case, $T$, $f$, and $g$ agree on the base. Hence $h=T^{-1}f$ and $k=T^{-1}g$ fix it pointwise. It suffices to apply (4).

We verify (6).
On each fivefold enlargement take $r(x_i)$ as the unit of length in the base.
In these coordinates both original maps $h,k$ are Lipschitz in the parameter.
Indeed,
\[
 d_\infty(h_x,h_y)\le L_0\big(d_\infty(f_x,f_y)+d_\infty(T_x,T_y)\big)/u(x),
\]
as we see by comparing $T_x h_x$ and $T_x h_y$.
The same holds for $k$.
For distant parameters, the bounded diameter of $P$ suffices.
In these units the weight is also Lipschitz, with a constant that may depend on $\rho$.
We carry out the replacement of \S\,2 on $\{0<\lambda<1\}$ separately in each ball.
By \S\,3.1, two sufficiently close parameters with intermediate weights belong to the same ball.
If one weight is zero and $0<\lambda'<1$, we compare using the old family, with an additional error of at most $Cu(x')\lambda'$ at the second point.
For weight one we use the new family and $1-\lambda'$.
By the bound on $\lambda$, the sets where the weight is zero and one are separated in the normalized base metric.
If both weights have the same extreme value, we apply the bound for the corresponding family.
We may decrease $c$ in (6) at each of the finitely many steps.
Finally, $D_N=D$.
\end{proof}

\smallskip\noindent\emph{Length estimate.}
Suppose a continuous map is Lipschitz with constant $C$ on each member of a finite closed cover in the induced metric.
The map increases path lengths by at most a factor of $C$.
Indeed, near each parameter value, the path meets only members of the cover containing the corresponding point of the path.
Parametrizing by arc length gives a pointwise upper bound $C$, and on each subinterval we apply the one-dimensional inequality for the upper derivative of the distance from the initial value.

\section{Radial transport}

\subsection{Monotonicity in the radius}
Let $M$ be complete with $\operatorname{curv}M\ge-1$ and $\dim M=n$, and let $G$ be a system of a fixed number of concave functions with a common Lipschitz bound in the region under consideration.
For $0<t\le R\le1$ and fixed $A>0$, set
\[
 X(p,t)=\left(\overline B_{At}(p),\ \widehat d_t=\frac{A\,d_M}{\sinh(At)},\
             \ell_{p,t}=\frac{G-G(p)}{t}\right).
\]
We need concavity only along minimizing segments from the center.
If there are no markings, add the zero marking.
By volume comparison, the normalized balls are uniformly totally bounded.
The markings are uniformly bounded and uniformly Lipschitz.
We say that a relation has \emph{full domain} if every point of the source has at least one image.

For $0<t\le b\le R$, let $U^p_{bt}:X(p,b)\rightrightarrows X(p,t)$ be the relation that sends $x$ to all points obtained by traveling a fraction $t/b$ of the way along minimizing segments $px$.
This relation decreases neither the markings nor the distances $\widehat d$.
For the markings this follows from concavity.
For the distances we use triangle comparison and observe that in the hyperbolic plane of curvature $-1$, radial expansion by a factor of $b/t$ on the ball of radius $At$ has Lipschitz constant $\sinh(Ab)/\sinh(At)$ by the polar coordinate formula for the metric and convexity of the ball.

\begin{lemma}
There is a bounded function $E(p,t)$, continuous in $t>0$ and nondecreasing as $t$ decreases, such that
\[
              |E(p,t)-E(p',t)|\le C d_M(p,p')/t .
\]
For every $\epsilon>0$ there is a uniform $\delta>0$ with the following property.
If $E(p,t)-E(p,b)\le\delta$, then the entire relation $U^p_{bt}$ has distortion at most $\epsilon$ in the metrics $d_M/b,d_M/t$, its image is $\epsilon$-dense, and the markings change by at most $\epsilon$.
\end{lemma}

\begin{proof}
For a marked compact space $X$, form the vector $V(\bar x)$ of pairwise distances and all coordinates of the markings of an ordered $m$-tuple $\bar x$ in $X$.
For all $m\ge1$ and all rational vectors $v$ of the corresponding length, enumerate the functions
\[
             I_{m,v}(X)=\max_{\bar x\in X^m}\min_\nu (V_\nu(\bar x)-v_\nu).
\]
Choose a strictly increasing $1$-Lipschitz function $\chi:\R\to(0,1)$ and put
\[
                  E(p,t)=-t+\sum_{j=1}^\infty2^{-j}\chi(I_j(X(p,t))).
\]
Every summand is monotone by radial comparison. Moving the center by $h$ changes the ball by at most $h$ in Hausdorff distance, as one sees by truncating minimizing segments. Matching points within distance $h$ changes every entry of $V$ by $O(h/t)$ independently of $m$. This proves the claimed bound. The same argument gives continuity at each positive radius.

Suppose the difference between the two values of $E$ tends to zero along a sequence of examples.
Then $b-t\to0$, although $b/t$ may tend to infinity.
Passing to a subsequence in common compact realizations, take limits $X,Y$ of the upper and lower marked balls and a limit $U$ of the closed graphs of the relations.
Uniform total boundedness and the bounds on the markings allow us to do this, for instance by taking limits of the tables of distances and markings on finite nets.
The limit $U:X\rightrightarrows Y$ has full domain and decreases neither distances nor markings.

Each $I_j$ is continuous under this convergence.
Thus monotonicity of the summands and strict monotonicity of $\chi$ give $I_j(X)=I_j(Y)$ for all $j$.
Hence for every finite tuple in $Y$ there is a tuple in $X$ with every coordinate of $V$ at least as large as the corresponding original coordinate.
Indeed, choose a rational vector $v$ with each coordinate slightly below the prescribed one.
Then $I_{m,v}(Y)\ge0$ and hence $I_{m,v}(X)\ge0$.
It remains to pass to the limit by compactness.
Choose such images for the first $m$ points of a countable dense sequence in $Y$, take a diagonal limit, and close the graph.
This gives a relation $W:Y\rightrightarrows X$ with the same two properties.

Consider the composition $WU$ on $X$. Start two trajectories with any prescribed first transitions $x_0\mapsto x_1$, $y_0\mapsto y_1$. By compactness there are arbitrarily close pairs $(x_i,y_i),(x_j,y_j)$ with $i<j$. Comparing two translates of each trajectory gives
\[
 d(x_0,x_{j-i})\le d(x_i,x_j),\qquad d(y_0,y_{j-i})\le d(y_i,y_j).
\]
Thus the two trajectories return simultaneously to within any prescribed distance of their respective starting points.
The distance between them and their markings are nondecreasing, so the first step must already preserve them.
Taking $x_0=y_0$ shows that the relation is single-valued.
The returns imply that the image is dense, and compactness gives surjectivity.
The same holds for $UW$.
Since neither factor decreases distances or markings, both inequalities are equalities already for $U$.
Thus it is an isometry onto $Y$ that preserves the markings.

The factors converting $\widehat d_b,\widehat d_t$ to the usual normalized metrics are $\sinh(Ab)/(Ab)$ and $\sinh(At)/(At)$.
Their difference tends to zero.
Failure of any of the three conclusions would contradict convergence of the graphs.
\end{proof}

\subsection{Changing the center}
The following comparison lets us apply Lemma~4 simultaneously over nearby points of the base.
Write $[p,x]_\theta$ for any point reached after traveling a fraction $\theta$ of the way along a minimizing segment from $p$ to $x$.

\begin{lemma}
Suppose $0<t\le b\le R$, $\theta=t/b$, $d(p,x),d(p',x')\le C_0 b$ and $h=d(p,p')\le t$. For $y=[p,x]_\theta$, $y'=[p',x']_\theta$ we have
\[
       \frac{d(x,x')^2}{b^2}\le C\left(\frac{d(y,y')^2}{t^2}+\frac ht\right).
\]
If, in addition, $U^p_{bt}$ satisfies the conclusion of Lemma~4, $x\in\overline B_{Ab}(p)$ and $y'\in\overline B_{At}(p)$, then
\[
          \frac{d(y,y')}{t}\le C\left(\epsilon+\sqrt{h/t}
                                      +\frac{d(x,x')}{b}\right).
\]
The constants depend only on $A,C_0,R$.
\end{lemma}

\begin{proof}
Realize the triple $p,x,x'$ isometrically in the hyperbolic plane of curvature $-1$, with $p$ at the origin $o$.
By the Lang--Schroeder version of Kirszbraun's theorem \cite[5.1]{AKP}, extend this map to a short map on all of $M$ and compose with $\log_o$.
The resulting short map $K:M\to\R^2$ preserves the distances from $p$ to $x,x'$.
Moreover, $|K(x)-K(x')|\ge c\,d(x,x')$ since the exponential map is Lipschitz on bounded balls.
Preservation of the distance between the endpoints of the first segment implies $K(y)=\theta K(x)$.

Put $v=K(y')$, $w=K(x')$ and $l=d(p',x')$. Then $|v|\le\theta l+h$, $|v-w|\le(1-\theta)l$ and $|w|^2\ge l^2-2lh$. Thus
\[
 |v-\theta w|^2=(1-\theta)|v|^2+\theta|v-w|^2-\theta(1-\theta)|w|^2
       \le Cth ,
\]
using $\theta l\le C_0t$ and $h\le t$. Hence $c\theta d(x,x')\le d(y,y')+C\sqrt{th}$, which gives the first inequality.

By density, choose $w$ in the upper ball and $v=[p,w]_\theta$ with $d(v,y')\le\epsilon t$. The first inequality with $\max(C_0,A)$ in place of $C_0$ gives $d(w,x')/b\le C(\epsilon+\sqrt{h/t})$. The distortion bound on the first relation gives
\[
                 d(y,v)/t\le d(x,w)/b+\epsilon .
\]
The triangle inequality finishes the proof.
\end{proof}

We compare the initial points of the segments at scale $t$ and their terminal points at scale $b$. The bound is independent of the ratio of these scales.

\section{Compactness and transport of a whole fiber}

\subsection{Compactness with a prescribed collar}
Consider a class of compact metric spaces with uniformly bounded diameters and uniformly bounded covering numbers at each scale.
At each point $x$ we require an open bi-Lipschitz chart from one of the models in a finite list as in \S\,1.1, with a common bound on the bi-Lipschitz constants.
The preimage of $x$ lies in a fixed compact subset of the model, and the image of the chart contains the full relative ball $B_\rho(x)$ for a common radius $\rho>0$.

We allow a distinguished closed subset with a prescribed collar of the form $P\times[0,\tau)$, where $P$ is a compact space as in \S\,1.1.
The collar is bi-Lipschitz with a common bound, and its image contains full relative balls of a common radius about the points of a smaller collar, including the distinguished subset.
In this case we require ordinary charts only outside the smaller collar, with a uniform margin from the distinguished subset.

We can make the ordinary charts arbitrarily small while keeping the list finite.
To do so, in each model cover the compact set of possible marked points by the interiors of finitely many smaller blocks with compact cores.
The lower Lipschitz bound and the original full ball in the image give a new uniform radius for the balls in the images.

\smallskip\noindent\emph{Compactness.}
Every sequence has a subsequence whose terms admit pairwise bi-Lipschitz identifications with a common constant. These identifications preserve the coordinates of a still smaller collar exactly.
We work with the original metrics, including those induced by ambient spaces.

Choose a Gromov--Hausdorff convergent subsequence and realize the convergence in a common compact metric space.
Denote its limit by $X$ and its terms by $X_j$.
Outside the smaller collars, choose finite nets of a sufficiently small fixed mesh.
Pass to a further subsequence on which the number of centers and the chart models are fixed and the marked points converge.
Take uniform limits of the charts on smaller compact neighborhoods and of the collar parametrizations on a smaller closed collar.
Both Lipschitz bounds pass to the limit.

For each possible marked point in the model, take two nested compact neighborhoods such that the smaller one maps into the ball of radius $\rho/2$ about the center.
The image of the larger neighborhood then contains full balls of a common radius about the images of points in the smaller one.
Indeed, points this close have preimages in the original chart, and the Lipschitz bound for the inverse places those preimages in the interior of the larger neighborhood.
The same holds for nested collars.
By compactness of the preimages, full balls of a slightly smaller radius persist in the limit.
Since the list is finite and the sets of marked points are compact, we can choose all radii and margins before choosing the mesh of the nets.
This gives open limiting charts covering $X$.
By identifying points with the same parameters, we obtain local open maps from fixed subsets of $X$ into $X_j$ that converge uniformly to the inclusion.
For any compact subset of the domain, the images of these maps contain full balls of a common positive radius about the images of all points in that subset.

Start with the collar, if present.
Suppose $P_j$ is already defined near a compact set $E$ on which it must be preserved, and a new ordinary chart gives a map $Q_j$ near a compact set $D'$.
In the new chart choose fixed open sets
\[
        E\cap D'\subset V_1\Subset V_2\Subset V_3
                \Subset\operatorname{dom}P_j\cap\operatorname{dom}Q_j .
\]
Since the image of $Q_j$ contains full balls, for large $j$ the maps $a_j=Q_j^{-1}P_j$ are defined on $V_3$ and are open embeddings.
They are uniformly bi-Lipschitz and converge uniformly to the identity.
Apply Lemma~A of the appendix in the new model chart with $U=V_2$ and $K=\overline V_1$, using a one-point parameter space separately for each $j$.
This gives uniformly bi-Lipschitz corrections supported in a fixed compact subset of $V_2$, with displacement $o(1)$.
Precomposing $Q_j$ with the correction gives agreement on a fixed neighborhood of $E\cap D'$.

Shrink the neighborhoods of $E$ and $D'$ so that their closures intersect only in the open set of agreement.
By compactness, the same formula then applies to any two sufficiently close points from different pieces.
For all other pairs, both bounds follow from convergence to the inclusion and a positive lower bound on the original distance.
This gives a single open embedding.
After finitely many steps we obtain an open embedding of the entire compact limit.
Its image is closed and $o(1)$-dense.
Each point of $X_j$ has a connected neighborhood containing a ball of a common positive radius, by local connectedness of the models and compactness of the sets of marked points.
Thus every component meets the image and the embedding is surjective.
It remains to compose two such identifications after inverting one of them.

\smallskip\noindent\emph{Consequences.}
Let $c_j:P\times[0,\tau)\to X_j$ be the prescribed collars. Fix a model $W$ with a distinguished subset $B$ and a map $b:B\to P$. If for every $j$ there is a bi-Lipschitz homeomorphism $f_j:W\to X_j$ satisfying $f_j(x)=c_j(b(x),0)$ for $x\in B$, then we can choose such homeomorphisms with a common constant.
Otherwise, take a sequence for which the best constants tend to infinity and transfer a single parametrization to every term of the subsequence obtained above. This transfer preserves the boundary values in the collar coordinates.

Without collars there is a finite list of compact models and a common bound $L$ for identifications with them. Otherwise we could choose the $j$-th member so as not to be $j$-bi-Lipschitz equivalent to any earlier one, contradicting the assertion. The models may be chosen from the class itself.

Moreover, for \emph{any} class with such a finite list, sufficiently accurate $\delta$-approximations can be replaced by $L^4$-bi-Lipschitz homeomorphisms with uniform error $\omega(\delta)\to0$.
Suppose we are given approximations $\theta_j:X_j\to Y_j$ with errors $\delta_j\to0$.
Passing to a subsequence, fix two models and choose $L$-bi-Lipschitz identifications $\alpha_j:P_1\to X_j$, $\beta_j:P_2\to Y_j$.
Then for $h_j=\beta_j^{-1}\theta_j\alpha_j$ we have
\[
 L^{-2}d(x,y)-\delta_j/L\le d(h_jx,h_jy)\le L^2d(x,y)+L\delta_j .
\]
The image is $L\delta_j$-dense.
A diagonal argument on a countable dense subset followed by comparison on finite nets gives a subsequence converging uniformly to an $L^2$-bi-Lipschitz homeomorphism $h:P_1\to P_2$, even if the $\theta_j$ are discontinuous.
The map $\beta_jh\alpha_j^{-1}$ has bi-Lipschitz constant at most $L^4$ and error at most $Ld_\infty(h,h_j)\to0$.
Thus the supremum, over approximations of error at most $\delta$, of the infimum of the errors of replacements with constant at most $L^4$ tends to zero.
This follows by the same subsequence argument.
Adding $\delta$ to this supremum gives $\omega$.

\subsection{Transport in local products}
Let $\pi$ be a Lipschitz projection onto a Euclidean base with compact fiber $S$ over $b_0$.
Suppose that at every point of the fibers over a fixed neighborhood of $b_0$ we have open bi-Lipschitz product charts compatible with the projection.
Assume a common bound on the bi-Lipschitz constants, uniform positive lower bounds on the margins in the base and on the radii of full balls in the images, and uniform bounds on the covering numbers of $S$.
Then over a smaller neighborhood of uniform size we obtain a bi-Lipschitz product with the entire fiber $S$.
For the qualitative assertion it suffices to have a proper projection and local products near the points of $S$.

Cover $S$ by finitely many smaller product neighborhoods.
Choose Lipschitz functions $\chi_i$ on the total space with supports lying a positive distance inside the corresponding charts and with sum one on a tube about $S$.
For example, normalize the distances to the complements of the smaller neighborhoods, bounding the denominator below by a small positive constant.
The radii of full balls in the images and the bounds on covering numbers control the tube radius, the margins, the number of steps, and the Lipschitz constants of the weights.

Move the base by successive homeomorphisms. For a fixed increment $\Delta$ let $H_{i-1}$ denote the composition so far, starting with $H_0=\id$. In the $i$-th chart use
\[
                 (b,y)\longmapsto
      \bigl(b+\Delta\,(\chi_i\circ H_{i-1}^{-1})(b,y),y\bigr),
\]
and use the identity outside the chart.
The transported support stays a positive distance inside the chart since all displacements are $O(|\Delta|)$.
For each $y$, the added term, extended by zero in the base variable, has Lipschitz constant less than $1/2$ for sufficiently small $|\Delta|$.
The contraction principle gives the inverse.
The same estimate, together with the Lipschitz bound in $y$, gives both Lipschitz bounds in the joint variables $(b,y)$.
For points on opposite sides of the chart boundary, use the margin between the support and the boundary for both the map and its inverse.
Since the number of steps is bounded in advance, we can impose the restrictions on $|\Delta|$ successively using the uniform bounds.

The resulting homeomorphism $H$ satisfies
\[
             \pi H(x)=\pi(x)+\Delta\sum_i\chi_i(x)
\]
wherever the products are used.
In particular, it takes $S$ into the fiber over $b_0+\Delta$.
Each point of this fiber is within $O(|\Delta|)$ of $S$, since its own chart allows us to move back to the base point $b_0$.
In the qualitative version, properness implies that the distance to $S$ tends uniformly to zero.
The inverse moves points by $O(|\Delta|)$, so their preimages lie in the tube where the sum is one.
This proves surjectivity without any assumption on the topology of the fiber.

The upper Lipschitz bound in $\Delta$ at fixed $x$ follows by induction on the number of factors in the composition.
At step $i$ the weight is exactly $\chi_i(x)$, evaluated at the original point.
Thus either the point stays fixed for both increments or both values are computed in the same chart.
For the joint bound on the inverse, first bound the distance between the base points using $\Lip\pi$, then compare over the same base point.

For domains with a distinguished boundary, take a two-sided collar as the first product and set $\chi_1=1$ on a smaller collar.
The other supports are separated from the seam.
Outside the smaller collar, the margin keeps points on the same side, and the same holds for the inverse.
To work near a lateral face of the base, we arrange in advance for all products to extend to a larger open cube, as in \S\S\,7 and~10.

\section{Beginning the proof of Theorem 2}

We proceed by induction on $m=n-k$.
The letters $c,C$ denote positive constants that may vary from line to line.
At each step we assume that the scales and finite lists from the preceding step are available for any fixed data.
Shrinking the base cube or incorporating a discarded base coordinate into $V$ again gives charts of the form (2) with the marked points in a compact core.
The Lipschitz bound on the inverse chart and the presence of a full ball in the original image ensure that the image still contains a full ball after shrinking.

\subsection{Tight maps}
The sign condition in (1) is Petrunin's condition for \emph{tight maps} \cite[8.1.1]{P}.
We use two facts from \cite[\S\,8.1, properties 3 and 5]{P}.
Omit any one function. Arbitrarily close to any given point there is a point at which all the remaining functions take strictly larger values.
If $f_i(y)>f_i(x)$ for all $i$, the map is open at $x$, provided that the minimizing segment $xy$ lies in the domain of concavity.
Indeed, regularity means that all the differentials are positive in a common direction.
By concavity along such a minimizing segment,
\[
             d_x f_i(\uparrow_x^y)\ge
                     \frac{f_i(y)-f_i(x)}{d(x,y)}>0.
\]
Conversely, we can approximate a direction in which all the differentials are positive by the direction of a minimizing segment and take a sufficiently short initial segment.
In particular, $n+1$ functions in such a system cannot admit a simultaneous strict increase in this sense, since the Lipschitz image of an $n$-dimensional space contains no nonempty open subset of $\R^{n+1}$.

At the boundary, semiconcavity is understood on the double, as in \cite[1.1.2]{P}.
To extend the functions from a smaller ball to the entire space, first subtract a constant from each function to make it negative.
Multiply it by a smooth nonnegative nonincreasing cutoff function of the squared distance to the center, equal to one on the smaller ball and supported inside the original ball.
The cutoff remains semiconvex under pullback by the folding map, since the squared distance pulls back to the minimum of two squared distances.
Considering second differences, we see from the signs and Lipschitz bounds of the factors that the product is semiconcave.
Extend the product by zero outside the support and add back the subtracted constant.

\smallskip\noindent\emph{Normalization.}
Suppose $k>0$.
In a small ball about $o$, concavity gives a lower bound of $c$ for each $df_i$ evaluated in the direction toward $z$.
Moving a distance $O(\epsilon)$ toward $z$ along a minimizing segment increases all the coordinates by at least $\epsilon$ for small $\epsilon$.
For $k=0$ we omit all such moves.
By a full product at scale $\rho$ we mean (2) after dividing distances and the increments of the base functions by $\rho$.

Often all coordinates exceed their values at $x$ by at least $cr$ at some point within distance $Cr$.
It suffices that concavity, the Lipschitz bound, and the sign conditions in (1) hold in a domain containing the segment in question and $B_{4c'r}(x)$ for a fixed sufficiently small $c'>0$.
Shorten the segment by a fixed factor so that its endpoint lies in $B_{c'r}(x)$, work at scale $c'r$, and divide the function increments by $c'r$.
This gives the hypotheses of the local theorem with new uniform data.
Indeed, after rescaling the simultaneous gain has a fixed positive lower bound and the first-order bounds are unchanged.
For all $x$ in a fixed small ball and $r\le1$ the estimate $\vol B_r(x)\ge c r^n$ follows from Bishop--Gromov comparison, using $B_1(o)\subset B_2(x)$.

\subsection{Construction of strictly concave functions}
For $k>0$ take a ball of a small fixed radius about $z$ on which $f_i\ge\eta/2$ for all $i$.
Its distance from $o$ has a uniform positive lower bound.
For $k=0$ take the part of $B_1(o)$ outside a small ball about $o$, choosing the ball so that the remaining volume is at least $v/2$.
In either case a maximal $\tau$-separated net has at least $c\tau^{-n}$ points by volume comparison.
Divide the distances to $o$ into intervals of length $\tau/8$ and choose $N\ge c'\tau^{1-n}$ points $a_i$ whose distances lie in one interval.
We can fix $N$ in advance for each $\tau$ by discarding excess points.
If $d(x,o)<\tau/16$, the distances from $x$ to these points differ by at most $\tau/4$.
Thus, by triangle comparison, the angle between any two directions from $x$ to distinct $a_i$ is at least $c''\tau$.

Put $g_i=\phi_i(d_{a_i})-\phi_i(d_{a_i}(o))$, where $1/2\le\phi_i'\le1$ and $\phi_i''=-D$ on the relevant interval.
We shrink the working ball after choosing $D$.

Fix a unit direction $w\in\Sigma_x M$.
At most $C(\nu+\tau)\tau^{1-n}$ of the separated directions above can belong to the band $|\cos d(w,u)|\le\nu$.
Indeed, normalize the volume on $\Sigma_x M$ to a probability measure $\mu$.
For $d=n-1$, Bishop--Gromov comparison with curvature bounded below by zero gives
\[
 \mu(B_{\delta\tau}(u))\ge(\delta\tau/4)^d,\quad
 \mu(B_\beta(w)\setminus B_\alpha(w))\le 1-(\alpha/\beta)^d\le C_d(\nu+\tau),
\]
where $\alpha=\pi/2-C(\nu+\tau)$ and $\beta=\pi/2+C(\nu+\tau)$.
Here $\diam\Sigma_x\le\pi<4$.
For small fixed $\delta$ the balls centered at the selected directions in the band are pairwise disjoint and lie in this annulus.
For $d=1$ the same estimate follows directly on a circle or interval.
Choose first $\nu$ and then $\tau$ small enough to make the number of such directions less than $N/2$.

In the first variation formula for each distance, independently choose a direction toward $a_i$ that maximizes the cosine of the angle with $w$.
Now writing $\mu$ for a positive concavity constant, we obtain
\[
 h=N^{-1}\sum_i g_i,\qquad
 N^{-1}\sum_i |d_x g_i(w)|\ge b_0>0,\qquad h''\le-\mu .
 \tag{8}
\]
The last inequality holds along unit-speed geodesics.
Indeed, comparison in $M$ gives $d_{a_i}''\le C$ in the working ball with a uniform constant, since the poles are separated from the ball.
The second derivative along a geodesic is a measure with nonpositive singular part.
Along each such geodesic $\gamma$ we have, in the sense of measures,
\[
  (g_i\circ\gamma)''\le\big(C-D((d_{a_i}\circ\gamma)')^2\big)\,dt .
\]
At points of simultaneous differentiability the mean of the squares is at least $b_0^2$ since $\phi_i'\le1$.
Taking $D$ sufficiently large gives any prescribed $\mu>0$.

For a sufficiently large fixed $A_0$, the functions
\[
 G_i=g_i+A_0 h,\qquad \sum_iG_i=C_0h,\qquad C_0=N(1+A_0)
\]
are uniformly strictly concave.
By (8) we have $\max_i|dG_i(w)|\ge b>0$.
Indeed, $dh=C_0^{-1}\sum_i dG_i$ and $dg_i=dG_i-A_0dh$, so we can take $b=b_0/2$.
Hence on every minimizing segment $[x,y]$ in the working ball we have
\[
             b\,d(x,y)\le 2\max_i\operatorname{osc}_{[x,y]}G_i .
\]
At the midpoint one of the right derivatives has absolute value at least $b$.
By concavity the corresponding function drops by at least $b\,d(x,y)/2$ toward one of the endpoints.

We check the sign conditions for each original coordinate $f$.
For $g=h$ or $g=G_i$ we have
\[
 d_xg(v)=-\sum_j c_j\max_{u\in U_j}\pair{u}{v},
 \qquad U_j=\Uparrow_x^{a_j},\qquad c_j\ge0,\quad\sum c_j\ge c>0 .
\]
Every $u\in U_j$ satisfies $d_x f(u)\ge c'$ by concavity and the choice of $a_j$.
Thus $d_xg(\nabla_x f)\le-c'\sum c_j$.
To check the sign with the functions in reverse order, take a supporting vector $\zeta$ for $f$ as in \cite[Lemma~1.3.7]{P}, so that $d_xf(v)\le-\pair{\zeta}{v}$.
Then $\pair{\zeta}{u}\le-c'$ for all $u\in U_j$, and
\[
 d_xf(\nabla_xg)\le-\pair{\zeta}{\nabla_xg}
                   \le-d_xg(\zeta)\le-c'\sum c_j .
\]
This uses only the defining inequalities for the supporting vector and the gradient on the metric cone.

The condition on the double is preserved.
The pullback of $d_{a_i}$ is the minimum of the distances to the two lifts of $a_i$ in the double.
It is semiconcave on the working domain, and composition with a smooth increasing function preserves semiconcavity.
For strict concavity of $h,G_i$ we used only comparison in $M$ itself.
All the new systems below consist of original coordinates and functions of this type.

\subsection{The initial rank \texorpdfstring{$k=n$}{k = n}}
Construct the same family $G_i$.
For two points $x,y$ in a sufficiently small fixed ball set $\Delta=\|F(y)-F(x)\|_\infty$.
Moving $y$ toward $z$ by $O(\Delta+\epsilon)$ gives a point $y'$ with $F(y')>F(x)$.
If $G_i(y')>G_i(x)$, all $n+1$ functions in the tight system $(F,G_i)$ would increase, contrary to \S\,6.1.
Letting $\epsilon\to0$ gives $G_i(y)\le G_i(x)+C\Delta$.
All these moves and segments stay a positive distance from the boundary of the working ball since $\Delta\le H d(x,y)$.

The same upper bound holds on the entire minimizing segment $xy$, since $F\ge F(x)-\Delta{\bf1}$ along it.
For a lower bound use concavity and the estimate with $x,y$ interchanged.
The oscillation bound of \S\,6.2 gives $d(x,y)\le C\Delta$.
By \S\,6.1 the map $F$ is open on a small ball.
Its image contains a fixed cube about zero.
Indeed, compactness of the closed ball implies that the boundary of the image lies in the image of the sphere. By the preceding estimate, the image of the sphere stays a uniformly positive distance from zero.
Restricting the inverse to this cube gives (2).

Henceforth $m>0$ and we assume that Theorem~2 has already been proved for $k+1$.

\subsection{The maximizer on a slice}
Choose $d_0>0$ small and fixed so that $B_{10d_0}(o)$ lies in the working ball.
Put
\[
 e=\max_i\max\{G_i(x):x\in\overline B_{3d_0}(o),\ F(x)\ge0\}\ge0 .
\]

Suppose $e\ge\epsilon>0$, where the threshold will be fixed below.
For $k>0$, move the maximizer a short distance toward $z$.
This gives a fixed simultaneous increase in the coordinates of $F$ and the selected function over their values at $o$.
Subtract the value of the selected function at $o$ and apply the induction hypothesis to $(F,G_i)$ at the scale specified in \S\,6.1.
The resulting chart preserves $F$.
Including the last coordinate in the fiber gives (2).

It remains to consider $e<\epsilon$.
For $|s|_\infty\le T$ put
\[
 m(s)=\max\{h(x):x\in\overline B_{d_0}(o),\ F(x)\ge s\}.
\]
For $k>0$, moving $o$ a distance $O(|s|)$ toward $z$ gives $m(s)\ge-C|s|$.
From any point of $B_{2d_0}(o)$ with $F\ge-|s|{\bf1}$ such a move gives $F\ge0$ inside $B_{3d_0}(o)$, so before the move $G_i\le e+C|s|$ for each $i$.
Here and below $|s|=|s|_\infty$.
For $k=0$ omit the moves and put $T=0$ in the localization estimates.

For $K_s=\overline B_{d_0}(o)\cap\{F\ge s\}$ and $u_s=m(s)-h$ we have
\[
          d(o,x)\le C(e+|s|+u_s(x)) \qquad(x\in K_s).             \tag{9}
\]
Indeed, on $[o,x]$ the same move gives an upper bound for each $G_i$, namely $e+C|s|$.
By concavity their sum is bounded below by $-C(|s|+u_s(x))$.
Subtracting the upper bounds for all other terms gives a lower bound for each $G_i$.
Now apply the oscillation estimate of \S\,6.2.

For small $u,T,e$, the sets $\{x\in K_s:u_s(x)\le u\}$ therefore lie in $B_{d_0/4}(o)$.
From now on all preimages, slices, maxima, balls in slices and bands are taken within $\overline B_{d_0}(o)$.
Estimate (9) keeps the parts of interest away from its artificial boundary.
Minimizing segments joining points in these parts stay inside the ball.
The maximizer $p_s$ is unique by strict concavity.
Moving it a distance $O(|s-s'|)$ toward $z$ when changing $s$ to $s'$ gives $\Lip m\le C$.
Uniqueness and compactness give continuity of $p_s$.

All constraints are active at $p_s$.
If $f_i(p_s)>s_i$, delete $f_i$ from $(F,h)$.
By \S\,6.1 we could increase $h$ and all $f_j$ with $j\ne i$ simultaneously while staying in $f_i>s_i$, contradicting maximality.
Thus
\[
 F(p_s)=s,\quad
 r(x)=m(F(x))-h(x),\quad
 D_s(u)=\{F=s,\ r\le u\},\quad
 \Sigma_{s,u}=\{F=s,\ r=u\}.                                  \tag{10}
\]
The function $r$ is Lipschitz in the domain under consideration and $D_s(0)=\{p_s\}$.
The letter $m$ without an argument denotes $n-k$.
We determine the topology of the sets in (10) below.

\section{Local charts at two scales}

\subsection{The difference of maxima}
Let $M_i(s)$ be the maximum of $B_i=G_i+h$ on $K_s$, and let $y_i$ be a point where it is attained.
Set
\[
 q(s)=\sum_i\max_{K_s}B_i-\max_{K_s}\sum_i B_i
     =\sum_i M_i(s)-(C_0+N)m(s).                               \tag{11}
\]
We have $q\ge0$, with $q(s)=0$ exactly when the functions $B_i$ have a common maximizer.
Adding $h$ to $G_i$ allows us to account simultaneously for the gain in $G_i$ and the loss of height.

Since $B_i(y_i)\ge B_i(p_s)$, we get $u_s(y_i)\le G_i(y_i)-G_i(p_s)\le C(e+|s|)$.
The last bound follows from the upper bounds on all $G_i$ in \S\,6.4 and $\sum G_i(p_s)=C_0m(s)\ge-C|s|$.
Thus by (9) all $y_i$ stay away from the artificial boundary.
Moving them toward $z$ when changing $s$ to $s'$, as in \S\,6.4, gives $\Lip M_i\le C$.
In particular,
\[
 \Lip q\le C,\quad 0\le q(s)\le C(e+|s|),\quad
 b\,d(p_s,x)\le q(s)+(C_0+N)u_s(x)\quad(x\in K_s).                \tag{12}
\]
To prove the last estimate, suppose $x\ne p_s$ and let $w$ be the initial direction of a minimizing segment from $p_s$ to $x$.
Its initial segment lies in $K_s$ by concavity of $F$ and the positive distance of $p_s$ from the artificial boundary.
Hence $\sum_i dG_i(w)=C_0dh(w)\le0$.
By \S\,6.2 some summand has absolute value at least $b$, so the sum of the negative parts is at least $b$.
Concavity on the whole segment and the inequality $M_i(s)\ge\max\{B_i(p_s),B_i(x)\}$ give
\[
 b\,d(p_s,x)\le\sum_i\big(G_i(p_s)-G_i(x)\big)_+
 \le\sum_i\big(M_i(s)-B_i(x)\big)=q(s)+(C_0+N)u_s(x).
\]

Fix $A>2(3/2+C_0+N)/b$.
Take $R>0$ so small that $2AR<d_0/2$ and (9) gives localization down to depth $4R$ for sufficiently small $e$ and $|s|$.
Next choose $0<T\le R$ and the threshold $\epsilon$ for $e$ so small that on the doubled cube $2Q$, where $Q=[-T,T]^k$, we have $q\le R/4$ and $q(0),r(o)\le R/8$.
Use the preceding estimates with $2T$ in place of $T$.
The choice is possible by (12) and $h(p_0)\le Ne/C_0$.
For $k=0$ the base is a point.

\subsection{Charts of rank \texorpdfstring{$k+1$}{k + 1}}
\smallskip\noindent\emph{Outer region.}
Let $x\in\Sigma_{s,r}$, $0<r\le 2R$.
At $p_s$ the gain in $h$ is exactly $r$.
Moving $p_s$ toward $z$ by a small fixed fraction of $r$ gives a simultaneous gain of at least $cr$ for $(F,h)$.
For $k=0$ use $p_s$ itself.
By (12) the point giving this gain is at distance at most $C(q(s)+r)$ from $x$.
Thus, for $r\ge q(s)/2$, \S\,6.1 gives a full product of rank $k+1$ with uniform bounds at scale $r$.
The change $(s,h)\leftrightarrow(s,m(s)-h)$ is uniformly bi-Lipschitz.
Near a lateral face of $Q$ shrink the product by a factor depending on $T/R$, using the extra room in $2Q$.
Thus we can preserve $(s,r)$ exactly.
For $0<r<q(s)/2$ the same argument still gives a product, but the constants now depend on $r/(r+q(s))$.
At a point of $\operatorname{int}(2Q)$ outside $Q$ we can also shrink the product according to the distance to the boundary of $2Q$.

\smallskip\noindent\emph{Inner region.}
Let $q=q(s)>0$ and $x\in D_s(3q/2)$.
Identity (11) gives
\[
 \sum_i\big(G_i(y_i)-G_i(x)-u_s(y_i)\big)=q+C_0u_s(x).           \tag{13}
\]
Thus for some $i$, putting $D=q+u_s(y_i)$, we have
\[
 G_i(y_i)-G_i(x)\ge q/N+u_s(y_i)\ge D/N,\qquad d(x,y_i)\le CD .
\]
The distance bound follows from (12) applied to $x,y_i$.
For $k>0$, move $y_i$ toward $z$ by a small fixed fraction of $D$ so as to retain half the gain and obtain $F\ge s+cD{\bf1}$.
Denote the resulting point by $y'_i$, and for $k=0$ set $y'_i=y_i$.
Since $q\le D\le C(e+|s|)$, take the point a fraction $q/D$ of the way along a minimizing segment from $x$ to $y'_i$.
By concavity, this gives a gain of at least $cq$ in every coordinate of $(F,G_i)$ at a distance of at most $Cq$.
Apply the induction hypothesis at scale $q$ and include the last coordinate in the fiber.
The resulting product preserves $F$.

\subsection{Positive level sets are bi-Lipschitz equivalent}
Consider $(F,r)$ over $\operatorname{int}(2Q)\times(0,2R)$, with the usual convention for $k=0$.
The map is proper by (9) and open by \S\,7.2.
Its image is nonempty.
Otherwise, in an open neighborhood of $p_0$ every point would be the unique maximizer for its own value of $F$.
Thus $F$ would embed a compact topological $n$-ball into $\R^k$ with $k<n$, which is impossible by invariance of domain.
Indeed, every nonempty open set contains a point with a neighborhood homeomorphic to $\R^n$ \cite[Theorem~5.4 and Corollary~6.7]{BGP}.
Consequently the image, being open and closed, is the entire base.

At positive height each fiber is compact.
Restricting the charts of rank $k+1$ to this fiber gives open charts of depth at most $m-1$.
By \S\,5.2 there is a bi-Lipschitz product over a neighborhood of each point of the base, though we do not yet have uniform bounds.
Since the base is connected, all positive level sets $\Sigma_{s,r}$ are bi-Lipschitz equivalent.
On a fixed vertical line over $s$ there is a bi-Lipschitz product over any compact interval of positive heights.
To construct it, join finitely many local products, first changing the fiber coordinate in each successive product by a fixed bi-Lipschitz transition map so that the parametrizations agree at the junction.
For nearby heights on opposite sides of a junction, move both points to the common level, displacing each by at most a constant times the difference in heights.
The Lipschitz bound on $r$ and the two estimates at the common level give both estimates for such a pair as well.
For distant pairs, compactness suffices.
Continuing the construction over a sequence of intervals tending to zero gives
\[
  D_s(u)\ \cong\ \operatorname{Cone}_{[0,u]}(\Sigma_{s,u}),\qquad 0<u<2R.
\]
Here the homeomorphism preserves height.
Continuity at the vertex follows from compactness and the uniqueness of $p_s$.
On every band away from the vertex the homeomorphism is locally bi-Lipschitz.

\section{Conical parametrization}

\subsection{A common model for the level sets}
Consider all $\Sigma_{s,r}$ with $s\in Q$, $0<r\le R$, $r\ge 2q(s)/3$, equipped with the metric $d_M/r$.
Their diameters are bounded by (12).
Uniform packing bounds follow from volume comparison in ambient balls of radius $Cr$.
Restricting the full products of \S\,7.2 to $\Sigma_{s,r}$ gives charts with uniform bounds whose images contain full relative balls.
The models come from a finite list of depth at most $m-1$, and the marked points lie in fixed compact sets.

By \S\,5.1 a finite list of compact models of depth at most $m-1$ suffices.
Retain one model from each bi-Lipschitz equivalence class in the list and fix bi-Lipschitz identifications of the other models in the class with this representative.
Since the list is finite, the bi-Lipschitz constant increases by at most a fixed factor.
By \S\,7.3 all the indicated pairs $(s,r)$ can now be treated using a single model $P$.
Rescaling each $P$ by a fixed factor gives $\diam P\le2$.

By \S\,5.2 we obtain products with the whole of $P$, as in (7), over neighborhoods of radius $\sigma r$.
For each fiber choose a fresh parametrization and cover the fiber by charts centered at points of a net whose mesh is a fixed fraction of the radius of the full ball in the image.
The packing estimate bounds the number of steps.
Choose $\sigma$ sufficiently small, taking $\Lip q$ and $T/R$ into account as well. We then stay over $2Q$ in the region $r'\ge q(s')/2$, $0<r'\le2R$, with room in the base for the product charts available there.
Thus the indicated region is covered by neighborhoods with a full product structure.

\subsection{Modifying a homeomorphism near the vertex}
\begin{lemma}
Let $h:C_1(P)\to X$ be a homeomorphism that is bi-Lipschitz on each closed annulus of positive radii.
Suppose a neighborhood of $h(0)$ admits a bi-Lipschitz chart onto a neighborhood of the center of the model $Z=\R^l\times C(J_0)$ that takes $h(0)$ to the center.
Then $h$ can be made bi-Lipschitz by changing it in an arbitrarily small neighborhood of the vertex, keeping the image of the vertex fixed.
\end{lemma}

\begin{proof}
Work in the coordinates of the chart in $Z$.
Set $W_v=h(C_v(P))$.
Take $0<t<a<1$ so that $W_a$ lies in the chart.
Choose a closed block $E$ centered at zero in $\operatorname{int}W_t$.
For sufficiently small $\lambda>0$,
\[
        W_{\lambda t}\subset\operatorname{int}E,\qquad
        \lambda W_a\subset\operatorname{int}W_t .
\]
We match the annulus to a scaled-down copy by changing the radius in two different coordinate systems.
In $Z$ take an increasing piecewise linear change of radius $A$ equal to dilation by $\lambda$ on a block containing $W_{\lambda t}$ in its interior, and to the identity outside $E$.
Define the second change $B$ on $\lambda W_a$ by
\[
 B\big(\lambda h(v,z)\big)=\lambda h(\beta(v),z),
\]
and by the identity elsewhere.
Here $\beta$ is an increasing piecewise linear homeomorphism of $[0,a]$ equal to $v/\lambda$ near $\lambda t$ and to the identity near the endpoints.
Such a choice is possible since $t<a$.
Both changes are bi-Lipschitz.
For $A$ this follows by radial scaling, since the ratio of the new radius to the old one and its reciprocal are bounded and the change is linear near zero.
For $B$ this follows because the change is confined to a compact annulus away from the vertex, with a margin on either side.

Both changes preserve $W_t$, and $A(W_{\lambda t})=\lambda W_{\lambda t}$ while $B(\lambda W_{\lambda t})=\lambda W_t$.
Thus $J=BAh$ maps $[\lambda t,t]\times P$ onto $W_t\setminus\operatorname{int}(\lambda W_t)$.
Near the outer edge $J(v,z)=h(v,z)$, and near the inner edge $J(v,z)=\lambda h(v/\lambda,z)$.
Hence the formulas
\[
       J_*(\lambda^j v,z)=\lambda^jJ(v,z),\qquad
       \lambda t\le v\le t,\quad j=0,1,\ldots
\]
extend across the junctions and agree in a neighborhood of each.
Outside $C_t(P)$ leave $h$ unchanged, and fix the vertex in the coordinates of $Z$.
The nested sets $\lambda^jW_t$ shrink to the origin, giving bijectivity and continuity there.
On any two adjacent annuli, both bounds follow from the local estimates and compactness, followed by a dilation.
For the other pairs use the positive distance from $W_t\setminus\operatorname{int}(\lambda W_t)$ to $\lambda^2W_t$ and the analogous gap in the domain.
After normalizing the larger annulus these bounds also cover the vertex.
For the unchanged outer region and the first annulus, compactness away from the vertex suffices.
\end{proof}

For $q(s)>0$ every bi-Lipschitz parametrization $P\to\Sigma_{s,q(s)}$ extends to a bi-Lipschitz homeomorphism $C_1(P)\to D_s(q(s))$ with some finite bi-Lipschitz constant.
Indeed, after a linear rescaling of height, \S\,7.3 gives $h$ with the required values on the base.
To apply Lemma~6, it remains to choose a chart centered at $p_s$.
The construction for the inner region in \S\,7.2, together with \S\,1.1, gives such a chart.

\section{Matching parametrizations of level sets}
\subsection{Correcting radial transport}
Shrink the cube $Q$ concentrically by a fixed factor so that a single product from \S\,8.1 covers the entire top face at $r=R$.
Retain the original cube to provide a margin.
We seek a single family satisfying (6) with $u(s,r)=r$ over the set
\[
             D=\{(s,r):s\in Q,\quad 0<r\le R,\quad r\ge 4q(s)/5\}.
\]
Start at $u=R$ with the family in the top product.
At each intermediate step, choose a height $u=u(s,r)\in[r,R]$ and parametrize $Y_{s,r}=\Sigma_{s,u(s,r)}$.
The coordinate $r$ always denotes the final height of the descent.
Thus the same construction applies over the zeros of $q$ without passing to a limit over truncated domains.

Apply \S\,4 with centers $p_s$, markings $G=(F,h)$, and the constant $A$ from \S\,7.1.
Put $E_s(t)=E(p_s,t)$.
By \S\,7.1 all balls of radius $At$, $0<t\le R$, lie in the region of concavity.
For $t\ge 4q(s)/5$, (12) implies that $\Sigma_{s,t}$ lies in $B_{At/2}(p_s)$.
For nearby $s,s'$ we have
\[
 d(p_s,p_{s'})\le C(q(s)+|s-s'|),\qquad
 |E_s(t)-E_{s'}(t)|\le C\,\frac{q(s)+|s-s'|}{t}.                   \tag{14}
\]
Indeed, let $F(x)=s$, $F(y)=s'$ for points in the fibers under consideration. Put $v=s\wedge s'$, taking the minimum coordinatewise. Then $v\in Q$ and both points lie in $K_v$. We have
\[
 u_v(x)=r(x)+m(v)-m(s)\le r(x)+C|s-s'|,
\]
and similarly for $y$. Applying (12) to both points with respect to the same maximizer $p_v$ and using the Lipschitz bound for $q$, we obtain
\[
 d_M(x,y)\le C\bigl(q(s)+|s-s'|+r(x)+r(y)\bigr).              \tag{14a}
\]
Taking $x=p_s$ and $y=p_{s'}$ gives the first estimate in (14). The second follows from Lemma~4.
For $k=0$ both differences vanish.

Suppose $R\ge b\ge t>0$, $t\ge4q(s)/5$, and $U^{p_s}_{bt}$ satisfies the conclusion of Lemma~4 with sufficiently small $\epsilon$.
The radial image of a point in $\Sigma_{s,b}$ need not lie in $\Sigma_{s,t}$.
For any prescribed $\xi>0$, choosing $\epsilon$ in terms of $\xi$ and the fixed data gives a homeomorphism
\[
 e:(\Sigma_{s,b},d_M/b)\longrightarrow(\Sigma_{s,t},d_M/t),
 \quad \BL e\le C_\xi,\qquad d_M(e(x),[p_s,x]_{t/b})\le\xi t .      \tag{15}
\]
Any fixed choice of minimizing segments works here.

Indeed, by (10) the level set in $X(p_s,t)$ has marking $(0,-1)$.
A point $y$ whose marking differs from this value by at most $\alpha$ satisfies
\[
 F(y)=s+O(\alpha t),\quad r(y)=t+O(\alpha t),\quad
 q(F(y))\le(5/4+C\alpha)t .
\]
For $k>0$ take $\alpha R$ smaller than the margin in the base cube.
Then $r(y)\ge q(F(y))/2$ and $0<r(y)\le2R$ for small $\alpha$.
The outer case of \S\,7.2 gives a chart of rank $k+1$ at $y$ on the scale $r(y)$.
Keeping the fiber coordinate fixed and replacing $(F(y),r(y))$ by $(s,t)$ corrects the marking by moving the point a distance $O(\alpha t)$.
By (12) the corrected point lies in the smaller ball.
For $k=0$ we correct only the height.
The same argument applies at scale $b$.

Choose a radial image of each point of the upper level set and correct its marking in the lower ball.
The resulting map to the exact lower level set has distortion $O(\epsilon)$ in the normalized metrics.
We check the density of its image.
Take any point of the lower level set.
Since the image of the relation is $\epsilon t$-dense in the lower ball, we can choose a point in the upper ball with a radial image within $\epsilon t$ of the given point.
Its upper marking differs from $(0,-1)$ by $O(\epsilon)$, since the lower markings are uniformly Lipschitz in the normalized metric and change by at most $\epsilon$ under transport.
Move the upper point by $O(\epsilon b)$ to reach the upper level set.
By the distortion bound for the entire relation, every radial image of the corrected point lies within $O(\epsilon t)$ of the given point.
The final correction in the lower ball moves the point by only $O(\epsilon t)$.
Apply the last consequence of \S\,5.1 to this $C\epsilon$-approximation between normalized level sets in the class of \S\,8.1, with accuracy $\xi/2$.
Requiring also that $C\epsilon\le\xi/2$ gives (15).

\subsection{Lipschitz transition heights}
For the $\epsilon$ chosen above, take $\delta$ from Lemma~4.
Put $H(s)=\min(R,\Lambda q(s))$.
Choose $\Lambda,K$ large enough that, in particular, whenever $|s-s'|\le R/K$, (14) applies and $C(\Lambda^{-1}+K^{-1})<\delta/3$.
Divide $[-R,2]$ into $J=\lceil 3(R+2)/\delta\rceil$ equal intervals by the points $\alpha_0=-R<\dots<\alpha_J=2$.
The mesh is at most $\delta/3$.
Put
\[
 b_j(s,r)=\max\left\{r,\ H(s),\
      \sup_{\substack{v\in Q,\ 0<\tau\le R\\ E_v(\tau)\ge\alpha_j}}
                   \big(\tau-K|v-s|\big)\right\}.
\]
Omit the supremum if the indexing set is empty.
These functions have a common Lipschitz bound since each function under the supremum is $K$-Lipschitz in $s$.
Since $-R\le E_s(t)<1$, we have
\[
               R=b_0\ge b_1\ge\dots\ge b_J=\max\{r,H(s)\}.
\]

\begin{lemma}
At every nontrivial step $b=b_j(s,r)>t=b_{j+1}(s,r)$ we have $t\ge\Lambda q(s)$ and $0\le E_s(t)-E_s(b)\le\delta$.
\end{lemma}

\begin{proof}
In this case $H(s)<R$, so $t\ge H(s)=\Lambda q(s)$.
Since $b>\max(r,H(s))$, there is a pair $(v,\tau)$ with $E_v(\tau)\ge\alpha_j$ and $b=\tau-K|v-s|$.
Indeed, it suffices to restrict to $\tau\ge b/2>0$.
On this compact set the function $(v,\tau)\mapsto E_v(\tau)$ is continuous by the continuity of $p_v$ and Lemma~4.
We have $\tau\ge b>\Lambda q(s)$ and $|v-s|\le\tau/K$.
Hence (14) gives
\[
                     E_s(b)\ge E_s(\tau)\ge\alpha_j-\delta/3 .
\]
For every $t<\tau\le R$ we must have $E_s(\tau)<\alpha_{j+1}$, since otherwise the pair $(s,\tau)$ would be admissible in the formula for $b_{j+1}$.
Letting $\tau$ decrease to $t$ gives $E_s(t)\le\alpha_{j+1}$.
Monotonicity and the mesh bound complete the proof.
\end{proof}

\subsection{Neighboring verticals}
Suppose we have already constructed a family $\Phi_x:P\to\Sigma_{s,b}$ over $D$ satisfying (6) for $u=b=b_j(x)$, where $x=(s,r)$. For $t=b_{j+1}(x)$ put
\[
               a_x(z)=[p_s,\Phi_x(z)]_{t/b}.
\]
When $b=t$, take the point $\Phi_x(z)$ itself. This map serves only for comparison and need not take values in the exact level set.

\begin{lemma}
Let $x'=(s',r')$ and $|x-x'|\le\gamma r$. For any small $\zeta>0$ we can arrange that
\[
                   \sup_z d_M(a_x(z),a_{x'}(z))\le\zeta t.
\]
It suffices first to take $\epsilon$ and $1/\Lambda$ small in terms of $\zeta$ and the original geometric bounds.
We can then decrease $\gamma$ according to the Lipschitz bounds for $b_j,b_{j+1}$ and the family already constructed.
\end{lemma}

\begin{proof}
If both steps are identities, (6) suffices.
Otherwise, interchanging the points if necessary, assume $b>t$ and prove the estimate with $\zeta/2$.
When interchanging the points we may double $\gamma$, since $r,r'$ are close in relative terms.
For any small $\nu>0$, decreasing $\gamma$ gives
\[
    |b-b'|/b+|t-t'|/t+\sup_z d_M(\Phi_x(z),\Phi_{x'}(z))/b\le\nu ,
\]
since $r\le t\le b$.
By (14) and Lemma~7 we have $d(p_s,p_{s'})/t\le C(\Lambda^{-1}+\gamma)$.
On the second segment replace the fraction $t'/b'$ by $t/b$.
The ratio of the two fractions is $1+O(\nu)$, so the point moves by $O(\nu t)$.
The resulting point $y'$ satisfies
\[
        d(p_s,y')\le d(p_s,p_{s'})+(A/2)t\, b'/b < At
\]
for small $\nu,\gamma,\Lambda^{-1}$.
By Lemmas~7 and~4 the relation along the first vertical satisfies the hypothesis of Lemma~5.
The second estimate in Lemma~5 bounds the desired ratio uniformly in $b/t$ by
\[
                   C\big(\epsilon+\sqrt{\Lambda^{-1}+\gamma}+\nu\big).
\]
It suffices for the step to be nontrivial along the first vertical.
\end{proof}

\subsection{Passing to the next height and choosing the constants}
Fix a center $x_i=(s_i,r_i)$ of the cover from \S\,3.1 with sufficiently small $\rho$.
At this center take the exact map $e_i\Phi_{x_i}$ from (15), or $\Phi_{x_i}$ itself if the step is the identity.
On the fivefold ball use a single product from \S\,8.1 centered at $(s_i,t_i)$, where $t_i=b_{j+1}(x_i)$.
Since $t_i\ge r_i$ and $b_{j+1}$ is Lipschitz, we can decrease $\rho$ so that the entire graph over the fivefold ball lies in this product.
Let $T^i_x$ denote its fiber maps at height $t=b_{j+1}(x)$ and put
\[
                  f^i_x=T^i_x(T^i_{x_i})^{-1}e_i\Phi_{x_i}.
\]
Here $e_i$ denotes the identity in the trivial case.
On this ball (6) follows from (7).
After normalizing the target metric by dividing by $t$, the fiberwise bi-Lipschitz constant of $T^i_x$ is bounded by the same constant $L_0$ from \S\,8.1, allowing for $t/t_i\in[1/2,2]$.
In the composition $(T^i_{x_i})^{-1}e_i\Phi_{x_i}$ we use the metric $d_M/b_j(x_i)$ on the upper level set and $d_M/t_i$ on the lower one.
Thus if the original family has constant $L_j$, the fiberwise constant of $f^i_x$ is at most $L_0^2 C_\xi L_j$ even when the ratio $b_j(x_i)/t_i$ is unbounded.
For fixed $z$ the resulting map differs from its value at the center by at most $C(1+\Lip b_{j+1})\rho r_i$.
Hence by (15) and Lemma~8 the error relative to $a_x$, in units of $t$, is at most
\[
              2\xi+2\zeta+C(1+\Lip b_{j+1})\rho .
\]
Lemma~3 gives the next family.

We specify the order in which the constants are chosen.
First fix the threshold $\eta$ from Lemma~3 in terms of $L_0$, the dimension of the base, and the finite list of models $P$.
Choose $\xi,\zeta<\eta/10$, then $\epsilon$ according to (15) and Lemma~8, then $\delta$, large $\Lambda,K$, and the subdivision into $J$ steps.
We defer the choice of $\gamma$ and then $\rho$ to each individual step, using the bounds already obtained.
The number of colors is independent of these choices.
Thus the constants may grow over a number of steps bounded in advance.

It remains to descend from $b_J$ to $r$.
We have $b_J/r\le 5\Lambda/4$.
Use the heights $\max\{r,(1-\beta)^i b_J\}$ until they reach $r$, where $\beta>0$ is fixed and small.
For each successive pair of heights $b,t$ put $a_x=\Phi_x$.
At the center of the fivefold ball, keep the fiber coordinate of $\Phi_{x_i}$ fixed in a single local product from \S\,8.1 when passing from $b$ to $t$.
Both base points lie in the product centered at $(s_i,t_i)$ for $\beta<\min(1/2,\sigma/4)$, and by (7) the transported map differs from the original one by $O(\beta t_i)$.
Again keep the resulting fiber coordinate fixed throughout the fivefold ball.
By (6) for the old family and (7) for the new one, the error in units of $t$ is at most $C\beta+C_j\rho$, where $C$ depends only on the data of \S\,8.1.
Choose $\beta$ in terms of $\eta$ before counting the steps, and $\rho$ separately at each step.
Lemma~3 applies again.
The number of such steps is at most $\lceil\log(5\Lambda/4)/(-\log(1-\beta))\rceil$.
This completes the descent to any prescribed positive height in $D$.

\section{Completion of the proof of Theorem 2}

\subsection{The outer region}
By \S\,9 we have parametrizations
\[
  \Theta(s,r,z)\in\Sigma_{s,r},\qquad z\in P,\qquad
  s\in Q,\quad 0<r\le R,\quad r\ge 4q(s)/5 .                     \tag{16}
\]
They satisfy (6) with $u(s,r)=r$. On the part of the model where $q(s)\le |u|\le R$ and $u\ne0$, set
\[
                 \Phi_*(s,u)=\Theta(s,|u|,z),\qquad u=(|u|,z)\in C(P).
\]
Here and below $|u|$ denotes the radius in the cone.
For $|u|>0$ this map is locally bi-Lipschitz with a uniform constant.
Indeed, (6) controls the change in the image both as the base point varies with $z$ fixed and as $z$ varies within a single fiber.
For the inverse estimate, recover $(s,r)$ using the Lipschitz functions $F,r$ on the image.
Using (6), transport one point to the fiber over the other base point while keeping its fiber coordinate fixed. Then apply the lower bound in that fiber.
For nearby base points the two radii are comparable.

\subsection{A collar in the ambient metric}
Denote the cube of \S\,10.1 by $Q^+$ and halve its side length, keeping its center fixed. Denote the resulting cube by $Q$. Retain $Q^+$ to extend the collar and the products of \S\,5.2 beyond the side faces.
Fix $s_0\in Q$ with $q_*=q(s_0)>0$.
Choose $c>0$ so that $c\Lip q\le 1/10$ and $cR/4$ is less than the gap between the cubes for $k>0$.
A uniform choice is possible since $q\le R/4$ and the ratio of the side length of the original cube to $R$ is uniformly bounded away from zero.
For $|s-s_0|\le c q_*$ we have $s\in Q^+$ and $q(s)\asymp q_*$. In this region, for $9/10\le t\le11/10$, the map
\[
                 (s,t,z)\longmapsto\Theta(s,tq(s),z)              \tag{17}
\]
is uniformly bi-Lipschitz with respect to the distances $|s-s'|+q_*(|t-t'|+d_P(z,z'))$ and $d_M$.

To verify this, join $(s,t)$ to $(s',t')$ by a segment at fixed $z$.
Its image in the base under $(s,t)\mapsto(s,tq(s))$ lies in the domain of (16) and has length at most $C(|s-s'|+q_*|t-t'|)$.
Subdividing the segment and applying (6) gives the upper bound.
Over each base point both estimates hold on the entire level set, even when it is discrete.
For the inverse estimate, recover $s$ and $t=r/q(s)$ from the point of $M$.
The Lipschitz bounds for $F,r,q$ control $|s-s'|+q_*|t-t'|$ in terms of the ambient distance.
Transport one point as above and use the lower bound on a single level set.

In each set $D_s(q(s))$, measured in units of $q(s)$, the smaller collar contains relative balls of a fixed radius centered on the outer boundary.
More precisely, the entire band $9/10\le r/q(s)\le1$ is covered by (17).
A point with $r/q(s)\ge0.94$ lies at a uniformly positive distance in these units from the complement of the band.
This follows from the Lipschitz bound for $r$.
The same argument separates the boundary $r=q(s)$ from the region $r\le0.97q(s)$.
In the total space, (17) covers the entire band over this base patch defined by the conditions on $F$ and $r/q(F)$.
The same inequalities, together with the bound for $F$, show that smaller collars over a smaller base patch contain full ambient balls of radius comparable to $q_*$.

\subsection{Filling the inner regions}
For $q(s)>0$ let $K'_s$ denote $D_s(q(s))$ with the distance $d_M/q(s)$.
Its diameter is bounded by (12), and its packing numbers are uniformly bounded by volume comparison in the ambient space.
Along the distinguished boundary we have (17).
In the region $r\le0.97q(s)$ use the products for the inner region from \S\,7.2.
Restrict them to $F=s$ and shrink them by a fixed factor using the gap to the boundary.
This gives the relative charts required in \S\,5.1.

For each individual $K'_s$, the prescribed boundary map $z\mapsto\Theta(s,q(s),z)$ extends by \S\,8.2 to a bi-Lipschitz homeomorphism $C_1(P)\to K'_s$.
By \S\,5.1 the constant can be chosen uniformly.
Otherwise, given a sequence with unbounded optimal constants, we could pass to a subsequence with fixed $P$ and transport a single parametrization to all sufficiently late terms of this subsequence, preserving the prescribed boundary values.
Since the extension fixes only the boundary values, the image of the vertex may move within $D_s(q(s))$.

Apply \S\,5.2 to the projection $F$ at $s_0$ on the scale $q_*$.
For $|s-s_0|\le\sigma' q_*$, $s\in Q$, we obtain a product with the entire set $D_s(q(s))$ as fiber.
For the first shift use (17) with fiber coordinates $(t,z)$.
On a smaller base patch take the weight of this shift to be one for $|t-1|\le0.06$, and on the larger patch require its support to lie in $|t-1|<0.09$.
We can arrange for the remaining interior weights to be supported in $t<0.97$ by multiplying a partition of unity there by the residual weight.
These supports are separated from the seam by at least a fixed fraction of $q_*$.
Parametrize the original fiber by the filling just obtained.
The product satisfies uniform estimates for the metric
\[
                |s-s'|+q_*d_{C(P)}(y,y'),\qquad y,y'\in C_1(P),
\]
and its value at $y=(1,z)$ is exactly $\Theta(s,q(s),z)$.
Indeed, in the smaller collar the first shift preserves $(t,z)$, and all subsequent shifts have zero weight by the formula involving $\chi_i\circ H_{i-1}^{-1}$ in \S\,5.2.
The filling itself need only agree with the prescribed map on the base of the cone.

To prove surjectivity, consider the two cases separately.
Every point of the new fiber with $r/q(s)\ge0.95$ can be moved back to the original fiber using (17) if we take the smaller collar to start at $0.94$.
There the first weight is one and all the others vanish.
For $r/q(s)<0.95$, first use an interior chart to move the point to the fiber over $s_0$ with displacement $O(|s-s_0|)$.
Thus the point in question is within $O(|s-s_0|)$ of the original fiber.
The inverse ambient shift of \S\,5.2 also has displacement $O(|s-s_0|)$.
Hence the preimage of the point under the full composition lies in the tube where the original weights sum to one. By the formula in \S\,5.2 its projection is $s-(s-s_0)=s_0$. For sufficiently small $\sigma'$ it remains in the interior, since before the inverse shift we have $q(F)-r>0.05q(s)$ and this function changes by at most $C|s-s_0|$.
This proves surjectivity for a uniform choice of $\sigma'>0$.

\subsection{Matching the fillings}
On $\{s\in Q:q(s)>0\}$ apply \S\,3 with both scales equal to $q(s)$ and with model $C_1(P)$.
For sufficiently small $\rho$, the product just constructed is available on each fivefold ball.
Use its maps both as the parametrizations to be glued and as the auxiliary parametrizations.
For each $s$ these maps agree on the base of the cone.
The second part of Lemma~3 gives a family $f_s$ satisfying (6) on $\{q>0\}$ with the same boundary values.
For $k=0$ a single filling suffices.

Set $\Phi_*(s,u)=f_s(u/q(s))$ for $|u|\le q(s)$ and $q(s)>0$, using dilation in the cone.
Where $q(s)\asymp q_*$, the substitution $u=q(s)y$ is uniformly bi-Lipschitz for the product metrics $|s-s'|+q_*d_{C(P)}(y,y')$ and $|s-s'|+d_{C(P)}(u,u')$ by the Lipschitz bound for $q$.
As in the outer region, recover $s$ using $F$ for the lower bound.
This gives both local estimates with uniform constants.
The two formulas for $\Phi_*$ agree at $|u|=q(s)$.

\subsection{The bi-Lipschitz estimate in the ambient metric}
On $Z=\{(s,0):q(s)=0\}$ put $\Phi_*(s,0)=p_s$.
We now have a bijection from $Q\times C_R(P)$ onto $\bigcup_{s\in Q}D_s(R)$.
Off $Z$ it is locally given by one or two compatible formulas on relatively closed pieces, with uniform estimates.

Let $(s,0)\in Z$ and $y=\Phi_*(t,u)$.
We have $r(y)\le |u|+q(t)$ and $q(t)\le C|s-t|$.
By (14a) with $x=p_s$ and $q(s)=0$ we obtain
\[
                   d_M(p_s,y)\le C(|s-t|+|u|).
\]
Conversely, $|s-t|\le C d_M(p_s,y)$ since $F$ is Lipschitz, and
\[
                   |u|\le r(y)+q(t)\le C d_M(p_s,y)
\]
by the Lipschitz bounds for $r,q$.
This proves both estimates at points of $Z$ and in particular establishes continuity.
By compactness the bijection is a homeomorphism.
By the observation in \S\,3.2 and the estimates on $Z$, the upper pointwise Lipschitz constants of the map and its inverse are uniformly bounded at every point.
Thus in both directions lengths increase by at most a fixed factor.

The preimage of $o$ lies over $s=0$ and has radius at most $\max\{q(0),r(o)\}\le R/8$.
In the neighborhood under consideration, the image of $\operatorname{int}Q\times C_{<R}(P)$ is defined by the strict conditions $F\in\operatorname{int}Q$, $r<R$.
This set is open and, by (9), separated from the artificial outer boundary.

Restrict to the concentric open cube of half the side length in $s$ and to the region $|u|<R/2$.
Here $r\le R/2$.
Every sufficiently short minimizing segment between points of the image stays in the larger open image by the margins for $F,r$ and the distance to the outer boundary.
The length estimate for the inverse map gives the lower bound for the ambient distance.
For points farther apart in the image, the bounded diameter of the model suffices.
The forward estimate follows from the length bound and the construction of paths in \S\,1.1.
All constants are uniform since the list of models $P$ is finite.
In the neighborhood under consideration, the smaller image consists precisely of the points for which $F$ lies in the open cube of half the side length and $r<R/2$, since $q\le R/4$.
It contains a full ball about $o$ by the bounds for $F,r$ and the margin in (9).
Take $V=C_{<R/2}(P)$ and $K=C_{R/8}(P)$.
Adjoin the list from the first case of \S\,6.4 and, if necessary, shrink the common base cube.
This proves Theorem~2. \qed

\section{Bi-Lipschitz stability with a linear error bound}

\begin{theoremprime}[a strengthening of Theorem~1]
Let $X,Y$ be complete connected $n$-dimensional Alexandrov spaces of curvature at least $\kappa$ such that $\mathcal H^n(B_1(p))\ge v>0$ at every point of both spaces.
Fix $H\ge1$.
Suppose that the map $\theta:X\to Y$ has $\delta$-dense image and satisfies
\[
 H^{-1}d_X(x,x')-\delta\le d_Y(\theta x,\theta x')\le H d_X(x,x')+\delta .
\]
If $0<\delta<\delta_0$, there is an $L$-bi-Lipschitz homeomorphism $P:X\to Y$ such that $d_\infty(P,\theta)\le C\delta$.
The constants $\delta_0,L,C$ depend only on $n,\kappa,v,H$.
\end{theoremprime}

\subsection{Choice of scale}
Suppose otherwise.
For each $j$ choose an example with $0<\delta_j<j^{-2}$ in which no homeomorphism has both a bi-Lipschitz constant at most $j$ and an error at most $j\delta_j$.
Divide both metrics by $r_j=j\delta_j$.
In these units the additive error is $1/j$.
It suffices to obtain a bounded bi-Lipschitz constant and an error of $o(1)$.

We use the rescaled distances throughout the rest of the proof.
Bishop--Gromov comparison gives a common positive lower bound on the rescaled volumes of unit balls and uniform packing bounds in balls of any bounded radius.
For large $j$ the new lower curvature bound is at least $-1$.
Thus Theorem~2 with $k=0$ applies to both spaces.
In dimension one the required charts follow directly from the classification of one-dimensional spaces as intervals or circles and the lower volume bound.
The zero-dimensional case is immediate.

\subsection{Approximation on a single ball}
There exist $c,\beta>0$ such that for every point $a\in X_j$ there is an open embedding
\[
 Q_a:B_{4c}(a)\longrightarrow Y_j,\qquad
 \BL Q_a\le L_0,\qquad d_\infty(Q_a,\theta_j|_{B_{4c}(a)})=o(1),
\]
whose image contains $B_\beta(Q_ax)$ for every $x\in B_{3c}(a)$.
The estimate is uniform in $a$.
We also require the preimage of $B_{4c}(a)$ under the source chart in (2) to lie in one of finitely many compact sets with a uniform margin.

Indeed, take charts $\alpha_j,\beta_j$ at $a,\theta_j(a)$ with a common bi-Lipschitz bound $B$ and with full balls of radius $b$ in their images.
Given any sequence of centers, pass to a subsequence on which both models are fixed and the marked points converge to $w,w'$.
The maps $\beta_j^{-1}\theta_j\alpha_j$ are defined on a fixed closed neighborhood of $w$ and take values in a fixed compact subset of the second model.
This follows from the upper distance bound for $\theta_j$ and the margins around the marked points.
Choose $\psi_j$ so that $d(\theta_j\psi_j y,y)\le 2/j$.
Then $d(\psi_j\theta_j x,x)\le 3H/j$, and $\psi_j$ satisfies both distance bounds with additive error $O_H(1/j)$.
Thus on a sufficiently small fixed closed neighborhood of $w'$ we have well-defined maps $\alpha_j^{-1}\psi_j\beta_j$.

Using finite nets and passing to a subsequence, we obtain uniform limits $f,g$ with bi-Lipschitz constants at most $B^2H$.
They take the limiting marked points to one another. Each composition is the identity wherever it is defined in the interior of the corresponding neighborhood.
Indeed, the upper bound with vanishing additive error allows us to pass to the limit along convergent sequences of arguments.
On smaller neighborhoods they are mutually inverse homeomorphisms between open sets.
Within the interior of the first neighborhood one can take the preimage of the interior of the second under $f$, and similarly for $g$.
The radii of these neighborhoods about the marked points have a common lower bound in terms of $B,b,H$ and the margins around the compact sets of marked points.

Choose $c$ so small that $\alpha_j^{-1}(B_{4c}(a))$ and its image under $f$ lie in these open sets with room to spare.
Then $Q_a=\beta_j f\alpha_j^{-1}$ has the required properties with $L_0=B^4H$.
Let us check the margin in the image.
First decrease $c$ so that the points under consideration in the second space remain inside the original full ball in the chart image.
Then all points sufficiently close to $Q_ax$, where $x\in B_{3c}(a)$, are mapped back by $\alpha_j g\beta_j^{-1}$ to points at distance less than $c$ from $x$.
This gives a uniform choice of $\beta$.
If the optimal approximation errors failed to tend to zero uniformly, there would be a sequence of centers contradicting the preceding argument.
We can choose maps whose errors are within $1/j$ of the infimum.

\subsection{Gluing in a bounded number of steps}
Choose a maximal $c$-separated net and color it with $N$ colors so that centers of the same color are more than $10c$ apart.
Since closed bounded balls are compact, the net is countable and locally finite. The packing estimate gives a uniform bound on $N$.
Let $E_i$ be the union of the closed $c$-balls of the first $i$ colors and set $u_i=c\,3^{-i}$.
At step $i$ we construct an open embedding on the set
\[
                    U_i=\{x:d(x,E_i)<u_i\}
\]
with a uniform bi-Lipschitz bound and error $o(1)$.
Since $X_j$ is geodesic, $U_i$ is the union of the open balls of radius $c+u_i$ of the first $i$ colors.

Suppose $P$ is already defined on $U_{i-1}$. In the new ball centered at $a$ we arrange for the maps to agree on a neighborhood of
\[
       K_a=\bB_{c+u_i}(a)\cap\{x:d(x,E_{i-1})\le2u_i\}.
\]
If $K_a$ is nonempty, its $u_i/2$-neighborhood lies in $U_{i-1}\cap B_{3c}(a)$ since $u_{i-1}=3u_i$.
The transition map $Q_a^{-1}P$ is defined on this neighborhood by the margin $\beta$ and the closeness of both maps to $\theta_j$.
There it is an open embedding with a uniform bi-Lipschitz bound and displacement at most $L_0d_\infty(P,Q_a)=o(1)$.

Apply Lemma~A in the source chart to extend the transition map from a neighborhood of $K_a$ to a correction supported in the neighborhood specified above.
Only finitely many compact sets and open neighborhoods are needed in model coordinates.
Indeed, the preimages of $K_a$ lie in a fixed compact set with a uniform margin.
Cover this set by finitely many small open balls and retain those that meet the preimage.
Take the union of their closures and the union of the concentric open balls of three times the radius.
If the common radius is small enough, the second union lies in the prescribed neighborhood in the chart.
There are only finitely many choices for each color.

Precompose $Q_a$ with the correction.
The resulting map is still defined on $B_{4c}(a)$ and has a uniform bi-Lipschitz bound and error $o(1)$.
On $U_i$ we proceed as follows.
Keep $P$ on the $u_i$-neighborhood of $E_{i-1}$ and use the corrected maps on the new balls of radius $c+u_i$.
The maps agree exactly on overlaps.
If $K_a$ is empty, no correction is needed. In particular, this is the case at the first step, when $E_0$ is empty.

Two points at distance $<u_i/2$ from each other, one in the old part and one in the new, both lie in the domain of $P$.
The new point is less than $3u_i/2$ from $E_{i-1}$ and hence belongs to $K_a$, where the maps agree.
For every other close pair a single chart suffices.
For pairs at distance at least $u_i/2$, both bounds follow from the inequalities for $\theta_j$ and the error estimate $o(1)$.
Indeed, the total additive error is $1/j+o(1)$, which is less than $u_i/(4H)$ for large $j$.
This proves both bounds and, in particular, injectivity.
Openness can be checked locally.

At $i=N$ we obtain an open bi-Lipschitz embedding of all of $X_j$.
Its image is closed by completeness, and $Y_j$ is connected.
In the original metrics the error is $o(1)j\delta_j<j\delta_j$ and the constant is bounded independently of $j$.
This is a contradiction.

For the class of compact spaces in Theorem~1, the required lower bound on the volumes of unit balls follows from Bishop--Gromov comparison.
For fixed $A$, all sufficiently close $Y$ belong to such a class by volume convergence \cite[10.8]{BGP}.
It remains to take $H=1$. \qed

\smallskip\noindent\emph{Order of the error.}
On the interval $[0,1]$ move one interior point by $\delta$ and fix all other points.
The resulting $\delta$-approximation has oscillation $\delta$ at that point, so its uniform distance from any continuous map is at least $\delta/2$.

\subsection{A relative version}

Write $N_t(S)=\{x:d(x,S)<t\}$. The following refinement allows us to preserve a prescribed part of the map.

\begin{relative}
Under the hypotheses of Theorem~$1'$, fix $B\ge1$. There exists $a>0$ with the following property. If for a closed set $S\subset X$ the restriction of $\theta$ to $N_{a\delta}(S)$ is an open $B$-bi-Lipschitz embedding into $Y$, then the homeomorphism $P$ can be chosen so that
\[
                               P|_S=\theta|_S .
\]
The constant $a$, the bounds $L,C$, and the threshold for $\delta$ depend only on $n,\kappa,v,H,B$.
\end{relative}

\begin{proof}
In the proof by contradiction in \S\,11.1 take $a=j$ together with $L=C=j$ and $\delta_j<j^{-2}$. At the new scale $\theta_j$ is an open $B$-bi-Lipschitz embedding on the unit neighborhood of $S_j$. Decrease $c$ so that $c<1/4$. In \S\,11.3 start with
\[
 E_0=S_j,\qquad u_0=c,\qquad U_0=N_c(S_j),\qquad P_0=\theta_j|_{U_0}.
\]
If $K_a$ is nonempty, we correct the chart even at the first step. At each step we adjoin to $E_{i-1}$ the closed $c$-balls of the next color. We still have $u_{i-1}=3u_i$, so $N_{u_i/2}(K_a)$ lies in the domain of the previous chart. The gluing step preserves this chart on $N_{u_i}(E_{i-1})$ and in particular on $S_j$. The initial error is zero. The remaining estimates in \S\,11.3 give the same contradiction.
\end{proof}

\smallskip\noindent\emph{When the source has no boundary.}
If $\partial X=\varnothing$, we may drop the hypothesis in Theorem~$1'$ that the image is $\delta$-dense. Indeed, in \S\,11.2 we take only the limit $f$ of the forward maps $\beta_j^{-1}\theta_j\alpha_j$ on a fixed closed neighborhood of the marked point $w$. The two bounds for $\theta_j$ imply that the limit is bi-Lipschitz. Choosing $c$ with the same margins in the charts as before, we obtain on $B_{4c}(a)$ a continuous injection $Q_a=\beta_j f\alpha_j^{-1}$ with the same bounds.

This injection is open by the local invariance of domain theorem \cite[Theorem~3.2 and the proof of Theorem~3.1]{KZ} applied to an open subset of a space without boundary. If the target has boundary, we regard the map as taking values in its double.
For $x\in B_{3c}(a)$ the image contains the ball of radius $c/(2L_0)$ about $Q_a x$. Otherwise take a minimizing geodesic of length less than $c/(2L_0)$ from $Q_a x$ to a point outside the image. Up to the first exit, its preimage lies in the compact set $\overline B_{c/2}(x)$ and has a limit by the inverse Lipschitz bound. Openness rules out a first exit. The proof in \S\,11.3 now applies without change. In particular, the image of $\theta$ is automatically $C\delta$-dense. When the source has boundary, the inclusion of a half-space into $\R^n$ gives a counterexample.

\subsection{Compactness in common coordinates}

Let $\mu_X=\mathcal H^n_X$ denote the volume measure on $X$ and $g_X$ the measurable Riemannian metric tensor on the set of regular points of $X$ \cite{OS}. We take tensor norms with respect to $g_X$.

\pdfbookmark[2]{Theorem A on compactness}{compa}
\begin{theoremA}[full statement]
Let $X_i,X\in\mathcal K(n,\kappa,D,v)$, $n\ge2$, and let $\theta_i:X\to X_i$ be $\delta_i$-approximations with $\delta_i\to0$. For all sufficiently large $i$ there exist homeomorphisms $F_i:X\to X_i$ and open sets $U_i\subset X$ such that
\[
 \begin{gathered}
 \BL F_i\le L,\qquad d_\infty(F_i,\theta_i)\le C\delta_i,\\
 \BL(F_i|_{U_i})\longrightarrow1,\qquad
                   \mu_X(X\setminus U_i)\longrightarrow0 .
 \end{gathered}                                                    \tag{A}
\]
Here $L,C$ depend only on $n,\kappa,D,v$. We use the ambient metrics on $U_i$ and $F_i(U_i)$, including for pairs of points in different components. Under the same identifications, for all $0<\alpha<1$ and $1\le p<\infty$ we have
\[
 \begin{aligned}
 F_i^*d_{X_i}&\longrightarrow d_X &&\text{in }C^{0,\alpha}(X\times X),\\
 F_i^*g_{X_i}&\longrightarrow g_X &&\text{strongly in }L^p(X,\mu_X),\\
 (F_i^{-1})_\#\mu_{X_i}&\longrightarrow \mu_X &&\text{in total variation}.
 \end{aligned}
\]
In particular, every sequence in $\mathcal K(n,\kappa,D,v)$ has a subsequence with these properties.
\end{theoremA}

\begin{proof}
On finitely many pairwise separated patches we match the coordinates given by distances to corresponding poles. Discontinuities may arise at the boundaries of the patches. We use \S\,11.4 to remove them while keeping the coordinates matched on smaller patches.

\smallskip\noindent\emph{Choice of charts.}
Set $d=d_X$, $\mu=\mu_X$. Fix $0<\epsilon<\min\{1,v\}$ and choose $\tau>0$ so that $(1+\tau)^2<1+\epsilon$. For each regular point $x\in X$ take a sufficiently good $n$-strainer $(a_\nu,b_\nu)_{\nu=1}^n$ at $x$. For some $r>0$ and all sufficiently large $i$ the maps
\[
 \phi(y)=\big(d(y,a_\nu)\big)_{\nu=1}^n,\qquad
 \psi_i(z)=\big(d_{X_i}(z,\theta_i a_\nu)\big)_{\nu=1}^n
\]
are open $(1+\tau)$-bi-Lipschitz embeddings of the balls $B_{4r}(x)$ and $B_{4r}(\theta_i x)$, respectively, into $\R^n$. Indeed, the strict comparison angle inequalities persist when the poles are replaced by their images, and the arm lengths are bounded away from zero. It suffices to choose the quality of the strainer and then the ratio of the radius to the shortest arm length as in \cite[Theorems~5.4 and 9.4]{BGP}.

For $y\in B_r(x)$ the point $\theta_i y$ lies in $B_{2r}(\theta_i x)$, and
\[
                 |\phi(y)-\psi_i(\theta_i y)|\le\sqrt n\,\delta_i.
\]
The image of $B_{4r}(\theta_i x)$ under $\psi_i$ contains the ball of radius $r/(1+\tau)$ about $\psi_i(\theta_i y)$. Indeed, by completeness the inverse chart extends to the closure of the image, and by openness of $\psi_i$ it maps the boundary of the image into the boundary of the original ball. Thus on $B_r(x)$ we have a well-defined open embedding
\[
 T_i=\psi_i^{-1}\phi,\qquad
 \BL T_i\le(1+\tau)^2,\qquad d_\infty(T_i,\theta_i)\le 2\sqrt n\,\delta_i .
\]
The last bound is uniform over all charts and all $\epsilon$.

\smallskip\noindent\emph{Simultaneous matching.}
The regular points form a set of full measure. Choose finitely many such balls $B_r(x)$ covering all but a set of measure less than $\epsilon/2$. Remove from each ball the union of the preceding ones and choose compact subsets $K_1,\ldots,K_m$ of the resulting Borel pieces so that the total additional loss of measure is less than $\epsilon/2$. Discard empty sets. Choose open neighborhoods
\[
             K_l\subset U_l\Subset V_l\Subset B_{r_l}(x_l)
\]
so that the closures of the sets $V_l$ are pairwise disjoint. Let $T_{i,l}$ denote the embedding constructed in the corresponding ball. Replace $\theta_i$ by $T_{i,l}$ on each $V_l$, keeping $\theta_i$ unchanged outside their union. The resulting map $\widehat\theta_i$ is a $\Delta_i$-approximation, where
\[
        \Delta_i=(1+4\sqrt n)\delta_i,\qquad
        d_\infty(\widehat\theta_i,\theta_i)\le 2\sqrt n\,\delta_i .
\]
Indeed, the distortion increases by at most twice the displacement, and the covering radius of the image increases by at most the displacement itself.

On $V=\bigcup_l V_l$ we obtain, for large $i$, an open $(1+\epsilon)$-bi-Lipschitz embedding. Within a single $V_l$ this has already been proved. Distances between distinct sets $V_l$ are bounded below by some $s>0$, so the relative error is at most $\Delta_i/s<\epsilon/(1+\epsilon)$ for large $i$.

Apply \S\,11.4 with $H=1$, $B=2$, and $S=\bigcup_l\overline U_l$. Bishop--Gromov comparison gives a uniform lower bound on the volumes of unit balls. For large $i$ we have $N_{a\Delta_i}(S)\subset V$. We obtain a homeomorphism $F_i$ agreeing with $\widehat\theta_i$ on $S$ and satisfying
\[
     \BL F_i\le L,\qquad
     d_\infty(F_i,\theta_i)\le C_1\Delta_i+2\sqrt n\,\delta_i .
\]
Only the starting index depends on $\epsilon$, the number of charts, and the distances between them. The constants $L,C_1$ remain uniform. On $U=\bigcup_l U_l$ the bi-Lipschitz constant is at most $1+\epsilon$ and $\mu(X\setminus U)<\epsilon$. Taking successively $\epsilon=2^{-j}\min(1,v)$ and increasing thresholds for $i$ gives (A) for the entire sequence from some index onward. If $\delta_i=0$, we take the isometry itself.

\smallskip\noindent\emph{Convergence in common coordinates.}
Set $d_i=F_i^*d_{X_i}$, $g=g_X$, $g_i=F_i^*g_{X_i}$, and $\mu_i=(F_i^{-1})_\#\mu_{X_i}$. Then
\[
 \|d_i-d\|_\infty\le(1+2C)\delta_i,\qquad \Lip(d_i-d)\le L+1
\]
in the sum metric on $X\times X$. By interpolation, for $\delta_i\le1$ we have
\[
                 \|d_i-d\|_{C^{0,\alpha}}\le C_\alpha\delta_i^{1-\alpha}.
\]
The same argument gives $\|P^*d_Y-d_A\|_{C^{0,\alpha}}\le C_\alpha\delta^{1-\alpha}$ when $\delta\le1$ for every $P:A\to Y$ satisfying both bounds of Theorem~1, including in dimension one.

In natural coordinates $\phi$ we have for almost every $x$
\[
 d(x,y)=|\phi(y)-\phi(x)|_{g(x)}+o(d(x,y)),
\]
as shown in \cite[Lemma~3.6 and \S\,7.1]{OS}. Rademacher's theorem and the chain rule apply in bi-Lipschitz coordinates. Such charts cover a set of full measure, and $F_i$ and $F_i^{-1}$ preserve null sets. Differentiating the two-sided distance bounds at regular points and using the definition of Hausdorff measure, we obtain almost everywhere
\[
          L^{-2}g\le g_i\le L^2g,\qquad
          L^{-n}\le\frac{d\mu_i}{d\mu}\le L^n.
\]
On the open set $U_i$ we may replace $L$ by $\BL(F_i|_{U_i})\to1$. On $X\setminus U_i$ both integrands in the next display are uniformly bounded, and the measure of this set tends to zero. Hence
\[
 \int_X|g_i-g|_g^p\,d\mu\longrightarrow0,\qquad
 \int_X\left|\frac{d\mu_i}{d\mu}-1\right|\,d\mu\longrightarrow0.
\]
It remains to apply Gromov--Hausdorff compactness of the class $\mathcal K(n,\kappa,D,v)$ and continuity of volume \cite[\S\S\,8--10]{BGP}.
\end{proof}

\smallskip\noindent\emph{Two examples.}
Even with the best choice of identifications, the global bi-Lipschitz constant may stay bounded away from one. Round the corners of the square $Q=[0,1]^2$ by setting $Q_r=[r,1-r]^2+\overline B_r(0)$ for $0<r<1/4$. Then $Q_r\to Q$, but every bi-Lipschitz homeomorphism $F:Q\to Q_r$ satisfies
\[
                  \Lip F\cdot\Lip F^{-1}\ge2,\qquad \BL F\ge\sqrt2 .
\]
Indeed, let $\gamma_t$ be a quarter circle of radius $t$ centered at a vertex $x$ of the square. The curve $F\gamma_t$ lies outside the open disk of radius $t/\Lip F^{-1}$ centered at $F(x)$. Its endpoints approach $F(x)$ from opposite sides along the $C^1$ boundary, since $F$ maps boundary onto boundary. Projection onto the closed disk does not increase length, and the angle between the radii to the projected endpoints tends to $\pi$. Thus
\[
       \Lip F\cdot\pi t/2\ \ge\ \operatorname{length}(F\gamma_t)
                     \ \ge\ (\pi-o(1))\,t/\Lip F^{-1}.
\]

The choice of identifications in Theorem~1 matters for tensor convergence. Divide the interval $[0,1]$ into $i$ equal subintervals and bisect each of them. Take the increasing piecewise linear map of the interval onto itself with slopes $1/2$ and $3/2$ on the first and second halves, respectively. It is $2$-bi-Lipschitz and differs from the identity by at most $1/(4i)$. Yet the square of the derivative is bounded away from one almost everywhere. In higher dimensions one can take the product with the identity map of a cube.

\smallskip\noindent\emph{Uniform version.}
For any pair $X,Y\in\mathcal K(n,\kappa,D,v)$ and any sufficiently accurate $\delta$-approximation $\theta:X\to Y$ one can choose a homeomorphism $F$ and an open set $U\subset X$ such that $\BL F\le L$, $d_\infty(F,\theta)\le C\delta$, and
\[
 \BL(F|_U)-1+\mu_X(X\setminus U)+\mu_Y(Y\setminus F(U))\le\omega(\delta),
                      \qquad\lim_{\delta\downarrow0}\omega(\delta)=0.
\]
Here $L,C$ and the modulus $\omega$ depend only on the parameters of the class.

Indeed, suppose otherwise. With $L,C$ fixed as above, there would be $\delta_i$-approximations $\theta_i:X_i\to Y_i$, $\delta_i\to0$, for which the left-hand side is bounded away from zero for all admissible choices of $F,U$. Passing to a subsequence, assume that $X_i\to Z$. By Theorem~1 take homeomorphisms $h_i:Z\to X_i$ with $\BL h_i\le L_0$ and distortion $o(1)$. For fixed $\epsilon>0$ choose patches in $Z$ of the form $U_l\Subset V_l$ and poles as above. Transfer the patches and poles to $X_i$ by $h_i$ and the poles to $Y_i$ by $\theta_i h_i$. The strict strainer inequalities persist for large $i$. The distortion bound $o(1)$ and the inclusions $\overline V_l\subset B_{r_l}(x_l)$ imply that $h_i(V_l)\subset B_{r_l}(h_i x_l)$ for large $i$. Distances between distinct patches and from $h_i(\overline U_l)$ to the complement of $h_i(V_l)$ decrease by at most a factor of $L_0$.

We match the charts directly between $X_i$ and $Y_i$. The distances to corresponding poles differ by at most $\delta_i$, since the second pole is the image of the first under $\theta_i$. Thus the bounds $L,C\delta_i$ remain unchanged. On $U=\bigcup_l h_i(U_l)$ the bi-Lipschitz constant is at most $1+\epsilon$, and the measures of the complements in the source and target are at most $L_0^n\epsilon$ and $L^n L_0^n\epsilon$, respectively. For sufficiently small $\epsilon$ this is a contradiction. \qed

\smallskip\noindent\emph{The multiplicative constant.}
Fix $H>1$. Under the hypotheses of Theorem~$1'$ for maps $\theta_i:X\to X_i$ in the same compact class with $\delta_i\to0$, we obtain, after passing to a subsequence,
\[
   \theta_i^*d_{X_i}\longrightarrow\rho\ \text{uniformly},\qquad
                   H^{-1}d\le\rho\le Hd .
\]
It suffices to extract a limit on a countable dense set and use the upper bound on finite nets. Since the images become arbitrarily dense, $X_i$ converges to $(X,\rho)$ in the Gromov--Hausdorff sense. Applying Theorem~A with the limiting metric $\rho$ gives all three modes of convergence to the corresponding data for this metric, but the displacement bound is now $o(1)$.

In general one cannot achieve both strong convergence and displacement $O(\delta_i)$ here. In the first coordinate of the unit cube use the maps $\theta_i$ from the interval example above. They are admissible with $H=2$ and any additive error $\delta_i=o(1/i)$, and $\rho=d$. The union $E_i$ of the first halves of the slabs has volume $1/2$, and its image has volume $1/4$. If $d_\infty(F_i,\theta_i)\le C\delta_i$, the volume of $F_i(E_i)$ is at most $1/4+2Ci\delta_i$. Thus the measures do not converge in total variation.

\subsection{Finiteness of types and the spectrum of the Hodge Laplacian}

\smallskip\noindent\emph{Finiteness.}
There are only finitely many bi-Lipschitz types in $\mathcal K(n,\kappa,D,v)$. If we choose one representative of each type, the identifications with these representatives can be made with a uniform bi-Lipschitz bound. Indeed, compactness and Theorem~1 give a finite cover by small balls in the Gromov--Hausdorff metric. Within each ball we can choose uniformly bi-Lipschitz identifications of all the spaces with the center. It remains to choose one identification for each pair of centers of the same type.

\smallskip\noindent\emph{Spectrum on forms.}
Let $M$ be a closed connected Riemannian $n$-manifold with $n\ge1$, $\sec M\ge\kappa$, $\diam M\le D$, and $\vol M\ge v$. Let $\lambda^+_{j,p}(M)$ denote the $j$-th positive eigenvalue of the Hodge Laplacian on $p$-forms, counted with multiplicity. Then for $j\ge1$ and $0\le p\le n$
\[
                   c j^{2/n}\le\lambda^+_{j,p}(M)\le C j^{2/n},
\]
where $c,C>0$ depend only on $n,\kappa,D,v$. The upper bound is due to Lott \cite[Theorem~1.3]{L}. Lott \cite[Proposition~1 and p.~918]{L0} related two-sided spectral bounds to the existence of a finite cover of the class by balls in the Lipschitz metric and conjectured that such a cover exists under the stated bounds. For $j=1$ the lower bound proves Lott's conjecture as stated in \cite[Conjecture~6.2]{AT}, even without assuming orientability. Its connection with bi-Lipschitz stability was noted in \cite[pp.~13--14]{AT} and \cite[Proposition~5.7]{HM}.

Choose a smooth representative for each bi-Lipschitz type occurring in this subclass. By Lott's Lemma~4.2 \cite{L}, the min--max values of $d^*d$ on forms modulo $\ker d$ are comparable to the corresponding values on the representative up to a common factor. By the Hodge decomposition, the positive spectrum in degree $p$ is obtained by merging two such lists in degrees $p$ and $p-1$. We omit empty lists. Counting the entries below each threshold shows that merging preserves the termwise comparison. Apply Weyl's law to the finitely many representatives and adjust the constants for the initial terms. \qed

\subsection{Euclidean volume growth and quasi-isometries}

Let $X$ be a complete connected $n$-dimensional Alexandrov space of nonnegative curvature, possibly with boundary. Suppose that for some $o\in X$ and some $v>0$
\[
                   \mathcal H^n(B_R(o))\ge vR^n\qquad (R>0).
\]
Inclusions of large balls and Bishop--Gromov comparison give the same bound for every choice of center.

\begin{theoremB}
For fixed $n,v$ one can choose a finite list of models $Z=\R^a\times C(P)$ as in \S\,1.1 and a constant $L$ such that every such $X$ is globally $L$-bi-Lipschitz equivalent to one of the models.

More precisely, let $a_X(x)$ be the largest number of Euclidean coordinates in a chart centered at $x$ (\S\,12.2). If $p$ minimizes $a_X$, the identification can be chosen to send $p$ to the center of the model. In particular, with uniformly bounded bi-Lipschitz constants,
\[
             (X,p)\simeq_{\mathrm{biLip}}(T_pX,0)
                         \simeq_{\mathrm{biLip}}(X_\infty,o_\infty),
\]
where $X_\infty$ is any pointed limit of $(X,d/R_j,p)$ as $R_j\to\infty$.
\end{theoremB}

\begin{proof}
In dimensions zero and one the assertion follows directly from the classification. For $n\ge2$ and each $R>0$ apply (2) with $k=0$ at the point $p$ of $(X,d/R)$. For the resulting chart $\Phi:V\to X$ we have $a_V(z)=a_X(\Phi(z))$ by openness. Thus the preimage $w$ of $p$ belongs to the set
\[
                     K_0=K\cap\{z:a_V(z)=\min_V a_V\}.
\]
In a centered chart with the maximal number of Euclidean coordinates, this number is constant along the axis. Off the axis, the positive radial coordinate gives one more coordinate, since in the link we can again choose a chart with a prescribed center. Thus $a_V$ is lower semicontinuous and $K_0$ is compact.

Cover $K_0$ by finitely many smaller blocks of such charts centered at points of $K_0$, leaving a margin in the larger blocks. In each block all possible marked points lie on the axis. A translation along the axis therefore centers the chart at the marked point with a uniform margin. The two bounds for the chart and the ball inclusion in (2) give charts on blocks of radius $c$ centered at the origin whose images contain $B_{c'}(p)$ in the metric $d/R$. The radii and bi-Lipschitz bounds are uniform since the original list of pairs $(V,K)$ is finite.

Returning to the original metric and applying dilations of the model, we obtain blocks of radius $cR$ whose images contain $B_{c'R}(p)$. As $R\to\infty$, pass to a subsequence with a single model. Compactness of closed bounded balls allows us to take limits on bounded sets simultaneously for the charts and their inverses. This gives mutually inverse global maps. Now consider blow-ups at $p$ and, separately, blow-downs at infinity. The model remains unchanged. Passing to the limit as before gives the assertions about the cones.
\end{proof}

The set of minimizers of $a_X$ maps precisely onto the axis. Thus in the ambient metric it is bi-Lipschitz equivalent to $\R^{\min a_X}$. For a Riemannian manifold without boundary we obtain a global bi-Lipschitz homeomorphism onto $\R^n$ with constant depending only on $n,v$. The choice of $p$ matters even for a Euclidean half-space, whose tangent cone at any interior point is $\R^n$.

\smallskip\noindent\emph{Compactness.}
Given a sequence of such spaces, choose minimizing points $p_i$ and a subsequence with a common model $Z$. After passage to a further subsequence, the distances transferred to $Z$ converge in $C^{0,\alpha}$ on compact subsets of $Z\times Z$ for every $0<\alpha<1$. This follows from the two uniform bounds, the Arzelà--Ascoli theorem, and interpolation. The limiting metric is complete and gives the pointed Gromov--Hausdorff limit, since balls of any fixed radius lie in a common compact ball of the model.

\smallskip\noindent\emph{Quasi-isometries.}
Suppose both spaces satisfy the hypotheses of Theorem~B. Theorem~$1'$ now allows an arbitrary additive error $\delta>0$ provided the image is $\delta$-dense. It suffices to divide both metrics by $R$ so that $\delta/R$ falls below the threshold in Theorem~$1'$. The lower bound on the volumes of unit balls is preserved. At the original scale we obtain $d_\infty(P,\theta)\le C\delta$ and $\BL P\le L$ with constants depending only on $n,v,H$.

\subsection{Inner parallel sets}

Let $X$ be a compact Alexandrov space of nonnegative curvature with nonempty boundary. Set $f=d_{\partial X}$ and $X_t=\{f\ge t\}$. For all sufficiently small $t>0$ there is a homeomorphism $P_t:X\to X_t$ such that
\[
     \BL P_t\le L,\qquad d_X(P_tx,x)\le Ct,\qquad
                  P_tx=x\quad\text{if } f(x)\ge Ct .
\]
The bounds and the threshold are uniform for a fixed dimension, an upper diameter bound, and a positive lower volume bound.

\begin{proof}
Let $M=\max f$, $D=\diam X$. In this class $M$ is uniformly bounded away from zero. Indeed, by \S\,11.6 it suffices to choose one representative of each bi-Lipschitz type. Homeomorphisms map boundary onto boundary by \cite[Theorem~3.1]{KZ} applied in both directions, and the identifications with the representatives have uniformly bounded bi-Lipschitz constants.

By Petrunin's theorem \cite[Theorem~3.3.1]{P}, the function $f$ is concave in the interior of $X$. Every minimizing geodesic with interior endpoints lies entirely in the interior of $X$ (see the proof of Theorem~1.1 in \cite{KZ}). Thus $X_t$ is convex and its metric agrees with the ambient metric. For $t<M/2$ it contains the ball of radius $M/2$ about a maximizer. Applying Bishop--Gromov comparison first in $X$ and then in $X_t$ gives the required lower bounds on the volumes of unit balls.

Fix $X_t$ pointwise. Move each remaining point a fraction $t/M$ of the way along a minimizing geodesic to a chosen maximizer. By concavity the image lies in $X_t$. For a starting point on the boundary one can take a limit of such geodesics from interior points. The resulting surjection moves each point by at most $Dt/M$. Apply \S\,11.4 with $H=B=1$, $\delta=2Dt/M$, and $S=\{f\ge t+2a\delta\}$. On $N_{a\delta}(S)$ the map is the identity and its image is open in $X_t$. Increasing $C$ gives both displacement bounds.

Moreover, $P_t$ maps $\partial X$ onto $\{f=t\}$. Indeed, the open convex set $\{f>t\}$ has closure $X_t$ and is the interior of $X_t$ in $X$. To see the two assertions, start at a point of level $t$ and move toward a maximizer and toward a nearest boundary point, respectively. Since $X_t\cap\partial X=\varnothing$, \cite[Theorem~1.1]{KZ} identifies its boundary with $\{f=t\}$. Comparing lengths gives the same bi-Lipschitz bound for the length metrics on corresponding components of $\partial X$ and $\{f=t\}$.
\end{proof}

\subsection{Maps of nets and exact extension}

Let $X,Y$ satisfy the geometric hypotheses of Theorem~$1'$, let $S\subset X$ be a $\delta$-net, and let $f:S\to Y$ be an $H$-bi-Lipschitz map with $\delta$-dense image. Choose a map $\pi:X\to S$ fixing $S$ pointwise and moving each point by at most $2\delta$. Then $f\pi$ satisfies the inequalities of Theorem~$1'$ with additive error $4H\delta$. Thus for sufficiently small $\delta$ there is a uniformly bi-Lipschitz homeomorphism $P:X\to Y$ whose restriction to $S$ differs from $f$ by at most $C'\delta$.

\smallskip\noindent\emph{Exact extension.}
If $n\ge2$, the net $S$ is $b\delta$-separated for some $b>0$, and at least one of the spaces $X,Y$ is locally bi-Lipschitz equivalent to $\R^n$, then we can arrange that $P|_S=f$. If $X$ satisfies this local condition, the assumption that the image is $\delta$-dense may be dropped by \S\,11.4. The bi-Lipschitz bound and the smallness threshold may also depend on $b$.

\begin{proof}
We can transfer local Euclidean bi-Lipschitz charts between $X$ and $Y$ using the homeomorphism $P$ constructed above. All such spaces $Y$ admit Euclidean bi-Lipschitz charts with a common bound $J$ and a uniform positive radius in both the domain and the image. Indeed, after a fixed rescaling apply (2) with $k=0$. For each pair $(V,K)$ occurring in a space locally bi-Lipschitz equivalent to Euclidean space, fix one such realization. It gives local Euclidean coordinates at every point of $V$. Cover $K$ by finitely many smaller coordinate neighborhoods with room to spare. Transfer these coordinates through $V$ to any other realization using the ball inclusion in (2).

Divide distances in $Y$ by $\delta$. The two families $A_s=P(s)$ and $B_s=f(s)$, $s\in S$, are each $\sigma$-separated, and $d(A_s,B_s)\le D$ with uniform constants $\sigma>0$ and $D<\infty$. For sufficiently small $\delta$ the charts cover balls of any prescribed radius.

First move each point $A_s$ slightly to a point $C_s$ so that all points of the two families $C$ and $B$ together are uniformly separated. In coordinates centered at $A_s$ choose one of the two points $\pm he_1$, where $h=\sigma/(20J)$. Their distances from $A_s$ are at most $\sigma/20$, and they are at least $2h/J$ apart. Hence the distance from $B$ to at least one of these points is at least $h/(2J)$. Otherwise both would be close to the same point of $B$, which is impossible. In coordinates a displacement by $v$ is realized by the map $x\mapsto x+v(1-|x|/(3h))_+$. The supports lie in pairwise disjoint balls of radius $\sigma/3$.

In coordinates centered at $C_s$ join this point to $B_s$ by a line segment. Detour around the other marked points of $C\cup B$ by replacing the chords of small disjoint balls about them by the shorter circular arcs. Take the radius of the balls to be one quarter of a uniform lower bound on the distances between marked points in coordinates. Such arcs exist since $n\ge2$, and the path length increases by a factor of at most $\pi/2$. The path stays at least the chosen radius away from all other marked points. Subdivide it into steps shorter than a quarter of this radius. Realize each step by a translation with a linear cutoff in a ball of half the radius. The number of steps and the Lipschitz constants of the maps and their inverses are uniformly bounded.

All moves with index $s$ take place in a ball of uniformly bounded radius about $C_s$. Choose $\delta$ in advance so small that the charts have room to spare on all these balls. By the packing bound, a bounded number of colors suffices to make the balls of each color pairwise disjoint. Perform the moves one color at a time. They fix all initial and final marked points with other indices. For each color both global bounds follow from the local ones by comparing lengths. It remains to compose the resulting correction with $P$.
\end{proof}

Absence of boundary alone does not suffice for exact extension. In $X=Y=\R^3/\{\pm1\}$ take a maximal $\delta/2$-separated net containing the vertex. Move only the vertex by $\delta/8$. This gives a $4/3$-bi-Lipschitz map with $5\delta/8$-dense image. No extension to a homeomorphism is possible, since the vertex is the only point without a Euclidean neighborhood.

\section{Extremal subsets and Fujioka's conjecture}

In \S\S\,12.1--12.3 we derive properties of extremal subsets and prove Fujioka's conjecture using the local statement of Theorem~2.
The first step uses the case $k=1$ with a uniform constant and the concave function from \S\,6.2.

\subsection{Local invariance implies extremality}
Let $X$ be a complete finite-dimensional Alexandrov space.
A closed subset $D\subset X$ is \emph{invariant under local bi-Lipschitz homeomorphisms} if every bi-Lipschitz homeomorphism between open subsets of $X$ maps the intersection of $D$ with its domain onto the intersection of $D$ with its image.

\setcounter{corollary}{2}
\begin{corollary}
Every such set $D$ is extremal.
\end{corollary}

\begin{proof}
The assertion is immediate for a one-point space.
In dimension one, invariance and closedness imply that any such proper subset consists of endpoints, which are extremal.
Suppose $\dim X\ge2$.
Assume that $q\notin D$, that the restriction $d_q|_D$ has a local minimum at $p\in D$, and that $p$ is not a critical point of $d_q$.
By the first variation formula, there are a unit-speed minimizing geodesic $\gamma$ starting at $p$ and a constant $0<c\le1$ such that
\[
             d_q(\gamma(t))-d_q(p)\ge c t
\]
for all sufficiently small $t>0$. Indeed, a direction of strict increase can be approximated by the direction of a minimizing geodesic.

We have $d_q''\le C$ for some $C>0$ in a fixed small neighborhood of $p$.
By Bishop--Gromov comparison, fix $v_0>0$ such that $\vol B_\rho(p)\ge v_0\rho^n$ for all sufficiently small $\rho$. Take the constant $L$ in Theorem~2 for $k=1$, $v=v_0$, $H=2$, $\eta=c/4$. For $0<\epsilon<\min(c/2,1/(2L))$, apply \S\,6.2 to the empty system to obtain a function $h$ with $\Lip h\le1$ and $h''\le-C/\epsilon$ in a possibly much smaller neighborhood.
If necessary, rescale the metric and the function together.
Then the function
\[
                   f=d_q-d_q(p)+\epsilon(h-h(p))
\]
is concave in this neighborhood, and its composition with the folding map of the double is semiconcave.
Indeed, the lift of $d_q$ to the double is the distance to the set of preimages of $q$ under the folding map.
For $\rho$ sufficiently small after the choice of $\epsilon$, apply Theorem~2 to $f/\rho$ in the metric $d/\rho$ with $H=2$, $z=\gamma(\rho/2)$ and $\eta=c/4$.
Rescaling does not change $L$.

In this chart $p=\Phi(0,w)$ and $f\Phi(s,u)=\rho s$.
Translation in the first coordinate is a local bi-Lipschitz homeomorphism.
Hence $x_t=\Phi(-t,w)\in D$ for all small $t>0$.
But
\[
 d_q(x_t)-d_q(p)
      \le-\rho t+\epsilon d(x_t,p)
      \le-(1-\epsilon L)\rho t .
\]
By the choice of $\epsilon$, the right-hand side is negative, contradicting minimality.
Extremality now follows from \cite[Theorem~4.1.2]{P} or \cite[Definition~2.14]{F}.
\end{proof}

\subsection{Local models and strata}
In \S\S\,12--13 we use the usual Euclidean cone and product metrics on tangent cones.
By the law of cosines, these are bi-Lipschitz equivalent to the metrics of \S\,1.1.

Theorem~2 with $k=0$ and the recentering procedure of \S\,1.1 give, at each point $p$, a bi-Lipschitz chart onto a neighborhood of the center in $Z=\R^a\times C(P)$, after local rescaling if necessary.
In dimensions zero and one this is immediate.
Blowing up the chart and its inverse gives a global bi-Lipschitz homeomorphism between $Z$ and $T_pX$ taking center to center.
Indeed, $Z$ admits exact dilations, both spaces are proper, and the rescaled domains and images contain balls whose radii tend to infinity.
Passing to the limit on bounded balls preserves both estimates and yields mutually inverse maps.
In particular, there is a bi-Lipschitz chart taking $p$ to the vertex of its own tangent cone.
The radius of such a neighborhood may depend on the point.

For compact $X$, this verifies the hypothesis of Lott's theorem on differential forms.
Indeed, restrict the image of the centered chart to an open truncated cone over $\Sigma_p X$.
This link has diameter at most $\pi$ and, in positive dimension, is a compact Alexandrov space.
By induction, starting with finite spaces in dimension zero, we conclude that $X$ belongs to the class $\mathcal C_n$ of \cite[\S\,5]{L}.
This confirms the conjecture stated before Theorem~1.16 in \cite{L}. Under the hypotheses of Lott's definition, the Laplacian on differential forms has compact resolvent, and its kernel is described by intersection homology \cite[Theorem~1.16]{L}. In the presence of boundary, we assume that for sufficiently small $\delta>0$ the open set $X^*=X^*_\delta$ of full measure in Lott's Example~2.1 is orientable \cite[\S\,2.1, p.~1742]{L}. On a smooth manifold with boundary this gives the relative boundary condition \cite[Example~2.13]{L}.

Let $a(p)=a_X(p)$ be the largest number of Euclidean coordinates in such a centered chart, allowing any compact link as in \S\,1.1.
This number does not exceed the dimension of $X$.
In a model with the maximal number of such coordinates, translations along the axis show that every point of the axis has the same local bi-Lipschitz type as $p$.
Off the axis, the positive radial coordinate gives at least one more Euclidean coordinate, and we can choose a chart in the link with the required center.
Thus $a(x)\ge a(p)$ in this neighborhood, with equality precisely on the axis.

In particular, the sets $\{a\le j\}$ are closed and hence extremal by Corollary~3.
On the main part $E^\circ$ of each primitive extremal subset $E$, the number $a$ is constant.
Indeed, $E$ is the smallest extremal subset containing any given point of $E^\circ$ \cite[Remark~2.17]{F}, so $\{a\le a(p)\}$ contains $E$ for every $p\in E^\circ$.
Moreover, all points of $E^\circ$ have the same local bi-Lipschitz type.
Fix one such point. The closure of the set of points of its type is invariant under local bi-Lipschitz homeomorphisms. Hence it is extremal and contains $E$.
In a maximal chart centered at any other point of $E^\circ$, points of the first type lie on the axis because their values of $a$ agree with that of the center, so they have the type of the second point.
The dimension of $E^\circ$ may be less than $a$, as at the vertex of a two-dimensional Euclidean cone of total angle at most $\pi$.

\subsection{Iterated spaces of directions}
\begin{corollary}
If $X$ has no nonempty proper extremal subsets, then it is locally bi-Lipschitz equivalent to Euclidean space and all its iterated spaces of directions are homeomorphic to spheres of the corresponding dimensions.
\end{corollary}
The assertion about iterated spaces of directions is Conjecture~1.3 of \cite{F}.
Fujioka proved the assertion about spheres for first-order links in general and for links of all orders in the polyhedral case \cite[Theorems~1.2 and~1.4]{F}.

\begin{proof}
The points admitting no Euclidean bi-Lipschitz chart form a closed subset invariant under local bi-Lipschitz homeomorphisms.
This subset is proper, since distance functions give bi-Lipschitz coordinates in a neighborhood of any regular point \cite{BGP,OS}.
By Corollary~3 it is empty.
Dimensions zero and one can be handled directly.

We explain why the existence of local Euclidean bi-Lipschitz charts implies the assertion for all links.
Let $\dim X=n$ and let $Z$ be an iterated space of directions of dimension $l$.
Successively taking tangent cones gives a bi-Lipschitz equivalence
\[
               \R^{n-l-1}\times C(Z)\ \simeq_{\mathrm{biLip}}\ \R^n .
\]
Indeed, blow up a Euclidean chart and its inverse, taking limits on bounded balls.
In the resulting cone, take the tangent cone at the point of radius one in the prescribed direction.
This splits off one more line and leaves the cone over the next space of directions as the transverse factor.
Repeat along the given chain.

Set $d=n-l-1$.
The local homology at a point of $\R^d\times\{0\}$ on the left is $\widetilde H_{*-d-1}(Z;\Z)$, so $Z$ is a homology sphere.
For $l\ge2$ the complement of the image of the axis in $\R^n$ is simply connected.
Indeed, approximate a loop in this complement by a homotopic polygonal loop and span the latter by a piecewise linear disk in $\R^n$.
The translations for which the disk meets the image of the axis form a set of measure zero.
Taking the difference of the two parametrizations shows that this set is covered by countably many Lipschitz images of sets of dimension at most $d+2<n$.
A sufficiently small admissible translation preserves the homotopy class of the boundary loop in the complement.
But the complement of the axis on the left is homotopy equivalent to $Z$.

We argue by induction on the dimension of the link.
A zero-dimensional link consists of two points.
If all lower-dimensional links are topological spheres, then $Z$ is a topological manifold by the conical neighborhood theorem \cite{Pe}.
In dimension one we obtain a circle. In higher dimensions, simple connectivity, the homology calculation, and the generalized Poincar\'e theorem give a sphere.
\end{proof}

\subsection{Spectral convergence on differential forms}
At the end of Remark~4.42 in \cite[p.~1760]{L}, Lott asks whether the eigenvalues of the Laplacian on forms converge under noncollapsing convergence of closed manifolds with a common lower bound on sectional curvature. He suggests that a lower bound on the curvature operator may also be needed. We show that the sectional curvature bound suffices.

Let $X$ be a compact $n$-dimensional Alexandrov space. For $X$ and each $X_i$, take the open subset of full measure in Lott's Example~2.1, choosing $\delta$ sufficiently small for the space in question. Denote these subsets by $X^*$ and $X_i^*$. In the presence of boundary, we assume that this subset is orientable before any further restriction, as in \S\,12.2. For spaces without boundary, orientability is not required. Let $H_p(X)$ be the Hilbert space of $L^2$-forms of degree $p$, and let $d_p$ be the closed exterior derivative with domain as in \cite[(2.12)]{L}. Let $\nu_{j,p}(X)$ be the min--max values \cite[(4.1)]{L} of the form
\[
 [\omega]\longmapsto\|d_p\omega\|^2,\qquad
 [\omega]\in\Dom d_p/\ker d_p\ \subset\ H_p(X)/\ker d_p.
\]
The quotient norm is the infimum of the norms of the representatives. We start the numbering at $j=1$ and count multiplicities. Our $\nu_{j,p}$ are denoted by $\lambda_{j,p}$ in \cite[(4.1)]{L}. Let $\lambda^+_{j,p}(X)$ be the $j$-th entry in the ordered union of the two lists $\nu_{\cdot,p}(X)$ and $\nu_{\cdot,p-1}(X)$. We take the lists in degrees $-1$ and $n$ to be empty. On a closed Riemannian manifold, the Hodge decomposition shows that the combined list gives the positive spectrum of the Laplacian on $p$-forms, as in \S\,11.6.

\pdfbookmark[2]{Spectral convergence. Lott's question}{lottconv}
\begin{spectral}
Let $X_i,X\in\mathcal K(n,\kappa,D,v)$, $n\ge2$, and suppose that $X_i\to X$ in the Gromov--Hausdorff sense. With the above conventions, for each $j\ge1$ we have
\[
 \begin{aligned}
 \nu_{j,p}(X_i)&\longrightarrow\nu_{j,p}(X) &&(0\le p<n),\\
 \lambda^+_{j,p}(X_i)&\longrightarrow\lambda^+_{j,p}(X) &&(0\le p\le n).
 \end{aligned}
\]
\end{spectral}
For closed manifolds of dimension one the assertion follows from convergence of the lengths of the circles.

\begin{proof}
Take the identifications $F_i:X\to X_i$ of Theorem~A. By the proof of Lott's Lemma~4.2 \cite{L}, transport of forms by a bi-Lipschitz homeomorphism preserves the domain of the exterior derivative and commutes with $d$. We explain how to transport the global test forms of \cite[\S\,2.1]{L}.

If $X^*$ is orientable, its orientation extends uniquely to the set of points of $X$ admitting a neighborhood homeomorphic to $\R^n$. Indeed, $X^*$ is dense and convex \cite[Example~2.1]{L}. In a coordinate neighborhood, any two points of $X^*$ sufficiently close to the center of the chart can be joined by a minimizing geodesic lying in both the neighborhood and $X^*$. Thus the orientation has constant sign in the chart near the center, and the extensions agree by density. Transport this orientation by $F_i$ and restrict it to $X_i^*$.

In the nonorientable case without boundary, the test forms are odd Lipschitz forms on the branched orientation double cover. The description of this cover in terms of local homology \cite[\S\,5.3]{Mi} gives an equivariant lift of $F_i$. This lift is bi-Lipschitz. Away from the branch locus the projection is a local isometry, and the distance from a branch point to any point equals the distance between their projections, since the base carries the quotient metric and the fiber over a branch value is a singleton \cite[Theorem~A]{HS}. Comparing lengths therefore turns the pointwise Lipschitz bounds for the lift and its inverse into global bounds.

Thus test forms can be transported in both directions. In the weak identity \cite[(2.12)]{L} we change variables on $X^*\cap F_i^{-1}(X_i^*)$ and its image. Remark~2.14 of \cite{L} allows this restriction to open sets of full measure.

Applying the same argument to $F_i^{-1}$ gives a single complex with common domains $\Dom d_p$, kernels, and ranges. In particular, the dimension of $\ker d_p/\im d_{p-1}$, the multiplicity of zero for the full Laplacian, is constant for all sufficiently large $i$. Thus only the inner products vary on this fixed complex. We now work with $d_p$ on the quotient by its kernel.

Set $H_p=H_p(X)$. Write the transported inner products as
\[
 \langle u,v\rangle_{i,p}=\langle G_{i,p}u,v\rangle_p,\qquad
               cI\le G_{i,p}\le CI.
\]
The matrix $G_{i,p}$ incorporates the inner product on alternating $p$-covectors induced by the inverse of the metric $F_i^*g_{X_i}$ and the density of $(F_i^{-1})_\#\mu_{X_i}$ with respect to $\mu_X$. By Theorem~A both factors converge in measure to their limiting values and are uniformly bounded together with their inverses. Thus $G_{i,p}\to I$ strongly on $H_p$. It suffices to check this on bounded forms and use their density.

Fix $p<n$. With respect to the limiting inner products, set
\[
 K=\ker d_p,\qquad Q=K^\perp\simeq H_p/K,\qquad R=\im d_p\subset H_{p+1}.
\]
The space $R$ is closed, and the operator
\[
             T:R\longrightarrow Q,\qquad T(d_pu)=[u],
\]
is compact by \S\,12.2 and \cite[Corollary~5.17 and the proof of Proposition~5.18, after (5.23)]{L}.

If the $X_i$ are closed smooth manifolds, Theorem~A and classical Hodge theory suffice for this step. Both properties are known on a single fixed $X_{i_0}$ for sufficiently large $i_0$. Transport by $F_{i_0}$ preserves them because the norms on the range and on the quotient are equivalent to the corresponding transported norms.

Let $P_Q,P_R$ be the orthogonal projections with respect to the limiting inner products. The transported inner products on the quotient and the range are given, respectively, by the operators
\[
 A_i=\big(P_QG_{i,p}^{-1}|_Q\big)^{-1},
 \qquad B_i=P_RG_{i,p+1}|_R .
\]
Indeed, for $u\in Q$ the representative $v\in u+K$ of least norm in the new inner product satisfies $G_{i,p}v\in Q$. Denoting this vector by $w$, we obtain $u=P_QG_{i,p}^{-1}w$ and $\|[u]\|_{i,p}^2=\langle w,u\rangle_p$. This proves the first formula. The second follows by restricting the inner product to $R$.

The spectra of all these positive operators lie in a common compact subinterval of $(0,\infty)$. By polynomial approximation, $A_i^{1/2}$ and $B_i^{-1/2}$ converge strongly to the respective identity operators. On the fixed Hilbert spaces, the operator $T$ with the new norms is represented by
\[
        T_i=A_i^{1/2}T B_i^{-1/2},\qquad \|T_i-T\|\longrightarrow0.
\]
The convergence follows from compactness of $T$. For the factor on the left we use uniform convergence on the closure of the image of the unit ball under $T$. For the factor on the right we apply the same argument to $T^*$ and use the self-adjointness of $B_i^{-1/2}$.

By the min--max principle, $s_j(T_i)=\nu_{j,p}(X_i)^{-1/2}$, where the singular values $s_j$ are listed in nonincreasing order. Indeed, the substitution $y=d_pu$ turns the ratio $\|d_pu\|^2/\|[u]\|^2$ into $\|y\|^2/\|Ty\|^2$ with the corresponding norms. For $p<n$ the range of $d_p$ is infinite-dimensional, as can be seen by taking forms with disjoint supports in a single coordinate chart. Hence $s_j(T)>0$ for every $j$. It remains to apply the inequality $|s_j(T_i)-s_j(T)|\le\|T_i-T\|$. The $j$-th entry of the ordered union depends only on the first $j$ entries of each nonempty list.
\end{proof}

\smallskip\noindent\emph{Remark.}
In the same unitary coordinates on the quotient by $\ker d_p$, the inverses of $d_p^*d_p$ have the form $T_iT_i^*$ and converge to $TT^*$ in operator norm. Applying the continuous function $s\mapsto s/(1+s)$ to these operators gives norm convergence of the resolvents at $-1$. The quotient by $\im d_{p-1}$ has the additional summand $\ker d_p/\im d_{p-1}$, a kernel of constant finite dimension. On this summand the resolvent is the identity under any unitary identification of the kernels.

\section{Nonspherical iterated links}
Let $X$ be an Alexandrov space that is a homology $n$-manifold over $\Z$ without boundary.
The first link at $p$ is $\Sigma_p X$.
At each subsequent step, take the space of directions at an arbitrary point of the preceding link.
For $1\le k\le n$, let $E_k$ be the set of points having at least one link of order $k$ that is not homeomorphic to $S^{n-k}$, and let $E_0$ be the set of points with no neighborhood homeomorphic to Euclidean space.
We prove analogues of Theorem~5.2 and Claim~5.3 of \cite{F} without the polyhedral hypothesis.

\begin{corollary}
All the sets $E_k$ are closed, invariant under local bi-Lipschitz homeomorphisms, and extremal. For $1\le k\le n-3$, the local Hausdorff dimension of $E_k$ at each of its points is $k-1$ or $k$. For $2\le k\le n$ we have
\[
                        \Sigma_p E_k(X)=E_{k-1}(\Sigma_p X).
\]
\end{corollary}
Here the left-hand side is the set of limits of directions to points of $E_k(X)\setminus\{p\}$ tending to $p$.

For $n\le3$ all the sets $E_k$ are empty by the low-dimensional classification. Henceforth assume $n\ge4$.

\subsection{The image of the axis under a bi-Lipschitz homeomorphism}
All links are themselves homology manifolds with the integral homology of spheres \cite[\S\,4]{F}.
For $1\le k\le n-2$, let $N_k(X)$ be the set of points having a link of order $k$ with nontrivial fundamental group.

\begin{observation}
Let $Z,W$ be iterated links of two Alexandrov homology manifolds, and suppose that both links have the same dimension $l\ge2$ and that $\pi_1 Z\ne1$.
Then every bi-Lipschitz homeomorphism
\[
             \R^j\times C(Z)\longrightarrow\R^j\times C(W)
\]
maps the first axis onto the second. In particular, passing to the complements gives $\pi_1 Z\simeq\pi_1 W$.
\end{observation}

If some point of the first axis maps to a point off the second axis, take the tangent cones at these points and pass to a limit of the rescaled maps and their inverses.
The source is unchanged, and the target gains one Euclidean coordinate.
Repeat this procedure as long as the image of the source axis is not contained in the new target axis.
The procedure terminates because the dimension of the Euclidean factor increases.
The target is then either Euclidean or of the form $\R^a\times C(P)$, $a>j$, where $P$ is path connected and the image $S$ of the source axis lies in the target axis.
Indeed, positive-dimensional links are path connected, and a zero-dimensional link consists of two points and gives the Euclidean case.

In the Euclidean case, the complement of $S$ is simply connected by \S\,12.3. In the other case, the complement is the union of the sets
\[
  (\R^a\setminus S)\times C(P),\qquad \R^a\times(0,\infty)\times P,
\]
where we identify $S$ with a subset of $\R^a$.
Every loop can be deformed into the second set.
Use this open cover to subdivide the loop into finitely many arcs and combine consecutive arcs of the same type.
On arcs in the first set, keep the longitudinal coordinate fixed and replace the transverse path by a path of positive radius with the same endpoints.
This is possible since $P$ is path connected, and contractibility of the cone gives a homotopy relative to the endpoints.
If the loop lies entirely in the first set, it suffices to deform the transverse coordinate to a nonzero constant.
Once the loop lies in the second set, contract its longitudinal coordinate to a single point outside $S$.
Such a point exists since $a>j$ and $\dim_H S=j$.
Contract the loop in the cone fiber over that point of the axis.
This contradicts $\pi_1 Z\ne1$.

Thus the original map takes the source axis into the target axis.
Its image is closed and, by invariance of domain in $\R^j$, open in the target axis.
This proves the observation.

\subsection{Invariance and closedness}
Suppose a local bi-Lipschitz homeomorphism takes $p\in X$ to $p'\in X'$.
Blowing it up gives a global bi-Lipschitz identification of the tangent cones.
We trace a prescribed chain of links of the source in the target.
At step $i$ we have an identification
\[
       \R^i\times C(Z_{i+1})\simeq_{\mathrm{biLip}}\R^i\times C(W_{i+1}),
       \qquad Z_1=\Sigma_pX,\quad W_1=\Sigma_{p'}X'.               \tag{18}
\]
For the next prescribed direction $\xi\in Z_{i+1}$, choose a point of $\R^i\times(0,\infty)\times\{\xi\}$ whose image lies off the second axis.
Such a point exists for dimensional reasons.
Taking tangent cones gives (18) for $i+1$ with $Z_{i+2}=\Sigma_\xi Z_{i+1}$ and $W_{i+2}=\Sigma_{\xi'}W_{i+1}$, where $\xi'$ is the direction coordinate of the image.
If $\pi_1Z_k\ne1$, apply the observation at $i=k-1$.
The inverse map gives the reverse inclusion, proving the invariance of $N_k$.

By the existence of the centered chart in \S\,12.2 and the dilations of the cone, $T_pX=C(\Sigma_pX)$ is itself a homology manifold.
At $(t,\xi)$ with $t>0$, its first link is the spherical suspension of $\Sigma_\xi\Sigma_pX$.
If we choose a nonpolar point, the next link is again a suspension, now of the next link in the chain starting at $\xi$.
Choosing a pole removes the suspension.
In the range of dimensions under consideration, all links that are suspensions are simply connected because their bases are path connected.
Thus $N_1$ is empty off the vertex and
\[
       (t,\xi)\in N_k(T_pX)\ \Longleftrightarrow\
                  \xi\in N_{k-1}(\Sigma_pX),\qquad 2\le k\le n-2. \tag{19}
\]
Indeed, in a chain ending in a link with nontrivial fundamental group, we must choose a pole at some step.
Delete the first choice of a pole of the distinguished suspension and project the preceding nonpolar directions onto the bases of the suspensions. This gives a chain of length $k-1$ starting at $\xi$ and ending in the same link.
Conversely, choose a pole immediately after the first suspension and continue along the given chain.
The vertex of the cone belongs to $N_k(T_pX)$ precisely when $p\in N_k(X)$.
For $k\ge2$ this means that the set on the right-hand side of (19) is nonempty.

Use the chart $X\to T_pX$ of \S\,12.2 centered at the point in question.
If $p\notin N_k$, then an entire neighborhood of $p$ is disjoint from $N_k$.
Thus $N_k$ is closed.
The set $N_1$ is discrete, and for $k\ge2$ the local model for $N_k$ at each of its points is the cone over the nonempty set $N_{k-1}(\Sigma_pX)$.
By induction on $k$, the local Hausdorff dimension there is $k-1$.
Indeed, the compact subset of the link has dimension $k-2$ by the induction hypothesis, and on each annulus of positive radii the cone metric is bi-Lipschitz equivalent to the product metric on the corresponding subset of the link times an interval.

\subsection{Passage to nonspherical links}
By Wu's theorem \cite[Theorem~1.2]{Wu}, every Alexandrov homology manifold of dimension at most three is a topological manifold.
In dimensions four and higher, a point has a Euclidean neighborhood if and only if its link is simply connected (see also \cite[beginning of \S\,4]{F}).
Thus by the generalized Poincar\'e theorem, for $1\le k\le n-3$ we have
\[
                    E_k=N_k\cup N_{k+1}.
\]
Indeed, a homology sphere of dimension at least three fails to be a topological sphere if and only if it is not simply connected or contains a point with no Euclidean neighborhood.
The second possibility can be detected from the next link and is ruled out in dimension three.
For $k\ge n-2$ and $k>0$ we have $E_k=\varnothing$ by the low-dimensional classification.
For $E_0$ we use the openness and topological invariance of the set of points with a Euclidean neighborhood.
This proves closedness and invariance for all $E_k$.
Extremality follows from Corollary~3.
For $1\le k\le n-3$ the local Hausdorff dimension of $E_k$ at each of its points is $k-1$ or $k$.

Let $2\le k\le n$. By definition, $p\in E_k(X)$ if and only if $E_{k-1}(\Sigma_p X)$ is nonempty. Thus for $p\notin E_k(X)$ both sides of the desired equality are empty by closedness of $E_k(X)$.

Suppose $p\in E_k(X)$. Under blow-up at $p$, the marked subset $E_k(X)$ converges to $E_k(T_pX)$. Indeed, for the open centered chart $g:U\to T_pX$ of \S\,12.2, local invariance gives
\[
             g(E_k(X)\cap U)=E_k(T_pX)\cap g(U).
\]
The entire set $E_k(T_pX)$ is closed and invariant under dilations. As $\rho\to0$, the images of the rescaled charts $\rho^{-1}g$ exhaust the cone. Using the approximations described below, we can extract from any sequence of scales a subsequence along which the charts and their inverses converge. This gives a global bi-Lipschitz homeomorphism $g_\infty$ of the cone onto itself preserving $E_k(T_pX)$. By closedness and invariance, every limit of points of the rescaled marked subset belongs to $E_k(T_pX)$. Conversely, for $y\in E_k(T_pX)$ the preimages of the fixed point $g_\infty(y)$ under the rescaled charts lie in the marked subset and converge to $y$.

The unit section of the limit is $\Sigma_p E_k(X)$.
Indeed, at scales $\rho\to0$ we can use the tangent cone approximations $x\mapsto(d(p,x)/\rho,\uparrow_p^x)$ with any choice of minimizing geodesic.
If the normalized radii tend to $t$ and the directions to $\xi$, then by hinge comparison the limsup of the normalized distance to the point at parameter $\rho t$ on a fixed unit-speed geodesic starting at the vertex in direction $v$ is at most $2t\sin(\angle(\xi,v)/2)$.
Approximate $\xi$ by geodesic directions and use the definition of the angle between fixed geodesics.
Compactness of the space of directions gives uniformity on bounded balls in the rescaled metric.
Thus every point of the unit section is a limit of directions to points of the subset.
For the reverse inclusion, take the scales $\rho=d(p,x)$ along a sequence defining such a limiting direction.
Applying (19) to both terms in the expression for $E_k$ gives the formula for the unit section for $2\le k\le n-3$.
In the remaining dimensions under consideration both sides are empty. \qed

\begin{corollaryunnumbered}
Let $\Sigma$ be an Alexandrov space of curvature $\ge1$ that is a homology $n$-manifold over $\Z$ without boundary. If $\Sigma$ contains $k+3$ points at pairwise distances strictly greater than $\pi/2$, then every link of order $k$ is homeomorphic to $S^{n-k}$, $1\le k\le n$.
\end{corollaryunnumbered}

This extends Fujioka's Corollary~5.5 to the nonpolyhedral case, as suggested in \cite[Remark~5.6]{F}.

\begin{proof}
For links of dimension at most two, the assertion follows from the classification. In higher dimensions suppose that $E_k$ is nonempty. By Corollary~5 it is extremal and its dimension $m$ is at most $k$. For $m\ge1$, applying Lemma~4.7 of \cite{F} to $m+3$ of the given points yields a contradiction. For $m=0$ we have $k=1$ and $E_1=N_1$, since a nonempty $N_2$ would have dimension one. Thus $E_1$ is discrete and each of its points is extremal. But three of the given points already rule out extremal points by \cite[Remark~4.10(2)]{F}.
\end{proof}

\section{Bi-Lipschitz extension from separated nets}
\label{sec:nets}

Alestalo, Trotsenko, and V\"ais\"al\"a \cite[\S\,4.4(ii)]{ATV} asked whether every bi-Lipschitz map from $\Z^n$ to $\R^n$ extends to a bi-Lipschitz map of $\R^n$ into itself. They asked the same question for an arbitrary separated net.
Dymond and Kalu\v za proved the planar case \cite{DKP} and the equivalence of the two questions in every dimension \cite[Theorem~1.1]{DK}.

We repeat the gluing argument of \S\,11 in Euclidean space without invoking the stability theorem.
In place of the deformation lemma for conical models, we can use the classical Euclidean theorem of Tukia and V\"ais\"al\"a.

\pdfbookmark[2]{Theorem 14.1. Extension from a net}{grid}
\begin{nettheorem}
Let $n\ge2$. Suppose $S\subset\R^n$ is $r$-separated and every point of $\R^n$ is within distance $R$ of $S$, where $r,R>0$. Every $H$-bi-Lipschitz map $f:S\to\R^n$ extends to a homeomorphism $F:\R^n\to\R^n$ with
\[
  \BL F\le C(n,H)(1+R/r)^{\alpha_n},\qquad
  \alpha_n=\begin{cases}
     4 & \text{if $n$ is even},\\
     4+4/(n^2-1) & \text{if $n$ is odd}.
  \end{cases}
\]
\end{nettheorem}
The first step of the proof shows that $f(S)$ is a $C_1(n,H)R$-net in $\R^n$ independently of~$r$.
For fixed $n,H$, the bound is polynomial in $R/r$, but our proof gives no effective estimate for the dependence of the constant on $H$. For $n=2$, Dymond and Kalu\v za obtained a bound that is also polynomial in $H$ \cite[Corollary~1.2]{DKP}.
In dimension one, interchanging two adjacent integers and fixing all the others rules out a homeomorphic extension.

The first step answers a question of Xie \cite[p.~2]{Xie} and Bowditch \cite[question following Lemma~6.4]{Bo} on approximating quasi-isometries of Euclidean space by bi-Lipschitz homeomorphisms.
Bowditch also asks whether the constants can be chosen uniformly.

\pdfbookmark[2]{Theorem 14.2. Quasi-isometric embeddings}{quasi}
\begin{nettheorem}
Let $n\ge1$, $H\ge1$ and $\delta\ge0$. If $\theta:\R^n\to\R^n$ satisfies
\[
 H^{-1}|x-y|-\delta\le|\theta(x)-\theta(y)|\le H|x-y|+\delta ,
 \tag{20}
\]
then there is a homeomorphism $P:\R^n\to\R^n$ such that
\[
              \BL P\le L(n,H),\qquad
              d_\infty(P,\theta)\le C(n,H)\delta .
\]
\end{nettheorem}

\begin{proof}[Proof of Theorem 14.1 from Theorem 14.2 and Lemma 14.3]
For each $x\in\R^n$, choose a nearest point $\pi(x)\in S$.
The map $\theta=f\pi$ satisfies (20) with $\delta=2HR$.
Take $P$ as in Theorem~14.2. Since $P$ is surjective and $d_\infty(P,f\pi)\le2HC(n,H)R$, we obtain the claimed density of $f(S)$.
The two systems of points
\[
                     a_s=P(s),\qquad b_s=f(s),\qquad s\in S,
\]
are each $\sigma$-separated, with $\sigma=r/\max\{L(n,H),H\}$, and $|a_s-b_s|\le D=2HC(n,H)R$. Lemma~14.3 gives a homeomorphism $G$ taking each $a_s$ to $b_s$. The required extension is $F=G P$.
\end{proof}

\subsection{Approximation of quasi-isometric embeddings}

We use the following consequence of Theorem~3.6 in \cite{TV}.
Let $K\subset\operatorname{int}K'\subset K'\subset U\subset\R^n$, where $K,K'$ are compact and $U$ is open.
Suppose a sequence of open $B$-bi-Lipschitz embeddings $h_j:U\to\R^n$ converges uniformly to the inclusion. For all sufficiently large $j$, we can choose homeomorphisms $A_j$ of $\R^n$ onto itself such that
\[
 A_j|_K=h_j|_K,\qquad A_j=\id\ \text{outside }K',\qquad
 \BL A_j\le B'(n,B),\qquad d_\infty(A_j,\id)=o(1).
\]
The smallness threshold depends on the prescribed displacement, whereas the constant $B'$ is independent of it.
The estimates are uniform for a finite list of triples and their translates.
See also \cite[Proposition~5.4]{Al}.

The authors of \cite{TV} assume $n\ge2$. On the line, omit the index $j$ and cover $K$ by the interiors of finitely many disjoint closed intervals in $\operatorname{int}K'$. Enlarge them slightly, keeping them disjoint and inside $\operatorname{int}K'$. On each original interval $h$ is increasing by closeness to the identity. Interpolate linearly to the identity at the ends of the enlarged intervals. The slopes on the added pieces tend to one.

\begin{proof}[Proof of Theorem 14.2]
For $\delta=0$ the image is open by invariance of domain and closed by completeness. In all other cases, argue by contradiction. Choose examples in which no homeomorphism has both a bi-Lipschitz constant at most $j$ and an error at most $j\delta_j$. Divide distances on both sides by $j\delta_j$, identifying both spaces again with $\R^n$. The resulting maps $\theta_j$ satisfy (20) with additive error $1/j$.

For each center $a$ there is a global $H$-bi-Lipschitz homeomorphism $Q_a$ with error $o(1)$ relative to $\theta_j$ on $B_4(a)$, uniformly in $a$. Otherwise take a sequence of centers $a_j$ for which this fails. The maps $x\mapsto\theta_j(a_j+x)-\theta_j(a_j)$ converge along a subsequence uniformly on compact sets by a diagonal argument on a countable dense set and the upper bound in (20). The limit is an $H$-bi-Lipschitz embedding of all of $\R^n$ into itself, hence onto as in the case $\delta=0$. Translating it back contradicts the choice of centers.

Color $n^{-1/2}\Z^n$ by the residues of the integer indices modulo an integer $m>10\sqrt n$. Let $E_i$ be the union of the closed unit balls of the first $i$ colors. Write $u_i=3^{-i}$, $U_i=N_{u_i}(E_i)$, where $N_s$ denotes the open $s$-neighborhood. Put $E_0=U_0=\varnothing$. On $U_i$ we construct an open embedding with bounded bi-Lipschitz constant and error $o(1)$. The bounds may depend on $i$.

Suppose we have constructed the embedding $P$ on $U_{i-1}$. For each new center $a$, set
\[
 K_a=\bB_{1+u_i}(a)\cap\{x:\dist(x,E_{i-1})\le2u_i\}.
\]
On $N_{u_i/2}(K_a)\subset U_{i-1}\cap B_4(a)$ the transition map $Q_a^{-1}P$ has a bounded bi-Lipschitz constant and displacement $o(1)$. Apply the local correction above with $K=K_a$ and $K'$ its closed $u_i/4$-neighborhood. By periodicity, the triples for any one color are translates of one another. Replace $Q_a$ by $Q_a A$. This map agrees with $P$ on $K_a$, and its error on $B_4(a)$ increases by at most $H d_\infty(A,\id)=o(1)$. If $K_a$ is empty, take $A=\id$.

Keep $P$ on $N_{u_i}(E_{i-1})$ and use the corrected maps on the new balls of radius $1+u_i$. They agree on overlaps. For a pair at distance $<u_i/2$ with one point in each part, the point in the new ball is within $3u_i/2$ of $E_{i-1}$ and belongs to $K_a$. Thus both points can be compared using $P$. Distinct new balls are far apart. At distances $\ge u_i/2$, (20) and the $o(1)$ error give both bounds with constant $2H$ for large $j$. This proves injectivity as well, and openness follows by invariance of domain.

There are only $m^n$ colors and the unit balls cover $\R^n$. The resulting embedding is onto by completeness and openness. Its bi-Lipschitz constant is bounded independently of $j$, and the error in the original metric is $o(1)j\delta_j$, a contradiction.
\end{proof}

\subsection{Matching two separated systems of points}

Navas \cite{Na} showed that a Delone set obtained from $\Z^n$ by moving its points a bounded distance can be mapped onto $\Z^n$ by a bi-Lipschitz homeomorphism when $n\ge2$. We need to map one separated system onto another with a prescribed correspondence between points and a bound on the bi-Lipschitz constant.

\begin{netlemma}
Let $n\ge2$ and let $(a_i,b_i)$ be pairs of points in $\R^n$, $i\in I$, with $|a_i-b_i|\le D$ for all $i$. Suppose the systems $(a_i)$ and $(b_i)$ are each $\sigma$-separated.
Then there exists a homeomorphism $G$ of $\R^n$ onto itself such that
\[
 G(a_i)=b_i,\qquad
 \BL G\le C_n(1+D/\sigma)^{2+p/q+q/p},
 \qquad p=\lfloor n/2\rfloor,\quad q=n-p .
\]
\end{netlemma}

\begin{proof}
Put $M=D+\sigma$, $T=M/\sigma$ and $h=\sigma/(20\sqrt n)$. Write $a_i=(x_i,y_i)$ and $b_i=(z_i,w_i)$ in $\R^p\times\R^q$. Perturb only $y_i$ and $z_i$, obtaining $a_i'=(x_i,y_i')$ and $b_i'=(z_i',w_i)$. We pass from one perturbed system to the other in two steps
\[
 (x_i,y_i')\ \longmapsto\ (z_i',y_i')\ \longmapsto\ (z_i',w_i).
 \tag{21}
\]
At each step we need to separate the transverse coordinates of nearby points. In the first step we measure proximity using the initial points $a_i$, and in the second using the final points $b_i$. This allows the two perturbations to be chosen independently.

Partition $\R^q$ into half-open cubes of side $h$. For each cube consider the indices with $y_i$ in that cube and join two distinct indices by an edge if $|a_i-a_j|\le12M$. Within the cube the $x_i$ are $\sigma/2$-separated since $|y_i-y_j|\le\sqrt q\,h$. Packing in $\R^p$ bounds the degree by $C_n T^p$. Thus the same palette of $N_q\le C_nT^p$ colors suffices for all cubes. We can color the vertices one at a time, using any available color, since any separated set in $\R^n$ is countable.

Subdivide each cube into $k_q^q$ equal cubes with $k_q=\lceil N_q^{1/q}\rceil$. Assign distinct centers to distinct colors and place $y_i'$ at the center assigned to its color in its cube. Centers in different original cubes are also at least $h/k_q$ apart. Thus
\[
 |y_i'-y_i|\le\sigma/20,\qquad
 |y_i'-y_j'|\ge h/k_q\quad\text{if }0<|a_i-a_j|\le12M .
\]
Apply the same construction to the $b_i$, interchanging the factors, to obtain $z_i'$ with
\[
 |z_i'-z_i|\le\sigma/20,\qquad
 |z_i'-z_j'|\ge h/k_p\quad\text{if }0<|b_i-b_j|\le12M .
\]
Here $k_q\le C_nT^{p/q}$ and $k_p\le C_nT^{q/p}$.

Realize the moves $a_i\mapsto a_i'$ simultaneously in disjoint balls of radius $\sigma/3$ by the maps
\[
             x\longmapsto x+(a_i'-a_i)(1-3|x-a_i|/\sigma)_+.
\]
The added term has Lipschitz constant at most $3/20$, so the contraction principle gives an inverse and a bi-Lipschitz constant of at most two. Do the same for $b_i\mapsto b_i'$ and apply the inverse of this second map at the end.

Each step in (21) has length at most $M$. For the first step, take product cylinders centered at $a_i'$ of radius $3M$ in the moving factor and $\rho=h/(3k_q)$ in the transverse factor. For $0<|a_i-a_j|\le12M$ the transverse balls are disjoint. For larger distances the cylinders are disjoint since each lies in the ball of radius $4M$ about $a_i$. For the second step center the cylinders at $b_i'$, interchange the factors and use $\rho=h/(3k_p)$. Now the same reasoning applies to the $b_i$.

In each cylinder let $u,w$ be the moving and transverse coordinates relative to its center. Write $u_0$ for the starting coordinate of the point and $d$ for its displacement vector in the moving factor. In the first step $u_0=0$ and in the second $u_0=-d$. Use the map
\[
 (u,w)\longmapsto
 \left(u+d\left(1-\frac{|u-u_0|}{2M}\right)_+
                   \left(1-\frac{|w|}{\rho}\right)_+,\,w\right).
\]
It is the identity outside the cylinder since $|u_0|\le M$. For fixed $w$ the added term has Lipschitz constant at most $1/2$ in $u$, so the map is bijective on every slice. In $w$ its Lipschitz constant is at most $M/\rho$. If the images are $(v,w)$ and $(v',w')$, then
\[
 |u-u'|\le |v-v'|+\tfrac12|u-u'|+(M/\rho)|w-w'|.
\]
This gives a bi-Lipschitz bound $C M/\rho$. The family of cylinders is locally finite. To see that gluing to the identity preserves the bound, subdivide line segments for both the map and its inverse.

Multiplying the bounds for the two steps and the small perturbations gives $C_nT^2 k_p k_q\le C_nT^{2+p/q+q/p}$. This yields the exponent $\alpha_n$ in Theorem~14.1.
\end{proof}

\section*{Appendix. Small deformations in conical models}
\addcontentsline{toc}{section}{Appendix. Small deformations in conical models}
We follow the argument of Siebenmann and Sullivan \cite[Appendix~B]{SS}, proceeding by induction on the depth of the models in \S\,1.1.
In \S\,2 we need the lemma for families of embeddings, and in \S\S\,5 and~11 for individual embeddings.
Compare \cite[p.~523, footnote~1]{SS} and \cite[Definitions 4.4--4.5]{Al}.

\subsection*{A.1. Statement and conventions}
\addcontentsline{toc}{subsection}{A.1. Statement and conventions}

\begin{lemmaA}[small deformations]
Let $X$ admit charts of finite depth as in \S\,1.1. Let $K\subset U\subset X$,
where $K$ is compact and $U$ is open. Suppose the open embeddings
$h_i:U\to X$, $i\in I\subset\R^d$, have a common bi-Lipschitz bound and
depend Lipschitz continuously on $i$ in the uniform metric.
It suffices to have these bounds on a fixed open
neighborhood $U_0$ of $K$ with compact closure in $U$.

If $\eta=\sup_{i\in I,\,x\in U_0}d(h_i(x),x)$ is sufficiently small, there
are homeomorphisms $H_i:X\to X$ agreeing with $h_i$ on a fixed neighborhood
of $K$, supported in a fixed compact subset of $U$, and moving points by
at most $C\eta$. The constant $C$, the smallness threshold and the
neighborhoods can all be chosen independently of the original Lipschitz
bounds. The maps $H_i$ satisfy new uniform bi-Lipschitz bounds and Lipschitz
bounds in the parameter, which may depend on the original bounds.
\end{lemmaA}

We prove a stronger statement allowing extra coordinates $u\in\R^j$
with the maximum norm, and numbers $0<a<b$. The maps are now open
embeddings $U\times\R^j\to X\times\R^j$, equal to the identity for
$|u|\ge a$. The estimates on $U_0$ are understood on $U_0\times\R^j$.
The homeomorphisms of $X\times\R^j$ must agree with the embeddings over
a neighborhood of $K$ for \emph{all} $u$ and be supported over a compact
subset of $U$ in $|u|<b$. The maps may change these extra coordinates.
We also allow a closed set $D\subset X$ to be kept fixed. If the
embeddings are the identity over $U\cap D^+$ for a fixed open
neighborhood $D^+$ of $D$, the extensions must be the identity over
a fixed neighborhood of $D$. Away from $U$ this follows from compact
support in $U$. For $j=0$ we drop the conditions involving $u$.

\emph{Domains and estimates.}
Inverses are defined on fixed smaller domains. Indeed, take a small
connected open neighborhood with closure inside a larger relatively
compact open set on whose closure the embedding is defined. For small
displacements the image of the boundary of the larger set misses the
smaller one. The image of the larger set thus meets the smaller one in a
nonempty subset that is both open and relatively closed. A finite cover gives
the assertion on compact sets. For the extra coordinates one need only
consider a bounded range, since outside it the maps are the identity.
On the common domain of the inverse maps we use
\[
 d(h_i^{-1}y,h_{i'}^{-1}y)
 \le \Lip(h_i^{-1})\,d(h_i h_{i'}^{-1}y,y).
\]
For compositions the parameter bounds follow by the triangle inequality,
and the displacement bounds add. A fixed change of chart multiplies a displacement
by at most its Lipschitz constant. All restrictions to smaller domains
use fixed positive margins. On the compact set in question, pairs closer than
a Lebesgue number for a finite open cover are treated in one chart. For
other pairs it suffices to keep the displacement below a quarter of that
number. For homeomorphisms supported in a fixed compact set one applies
this argument on a compact neighborhood of the support, also for the
inverses. We discuss the two constructions with infinitely many copies
of a chart separately below.

\emph{Successive corrections.}
Suppress the parameter $i$. Given a homeomorphism $G$ already constructed,
extend the residual embedding $G^{-1}h$ and compose $G$ on the right
with this correction. Include previously treated compact sets in $D$,
shrinking the neighborhoods of agreement by fixed amounts. For $u$ use
a finite increasing sequence of support radii from $a$ to $b$. Choose
the smallness thresholds in reverse order. Only displacement estimates
enter these choices.

\emph{Locality.}
Cover $K$ by the interiors of finitely many compact sets lying strictly
inside charts in $U_0$ and treat them successively. Corrections compactly
supported inside charts extend by the identity. Thus it suffices to prove
the strengthened statement in the models themselves.

\subsection*{A.2. Filling a hole in a homogeneous model}
\addcontentsline{toc}{subsection}{A.2. Filling a hole in a homogeneous model}

In a product of Euclidean factors and at most one cone let $R$ be the
maximum of the factor radii, allowing fixed positive weights. On any
closed annulus $0<c\le R\le C$ the direction $y/R$ and the logarithm of
the radius give bi-Lipschitz coordinates with the product metric. This
follows from the triangle inequality, exact scaling by dilations, and
the linear estimate along rays.

For families we use uniform bi-Lipschitz bounds on a common finite cover of the annulus under consideration.
In A.3 the fixed inverse branches and cutoff regions provide these bounds.
Suppose an open locally bi-Lipschitz embedding $h$ close to the identity
is given on an open annulus about the origin. We will retain it on the
outer part of a smaller annulus and extend it across the hole. Put
$t=-\alpha\log(R/R_*)$, choosing $\alpha>0$ and $R_*$ so that the
annulus contains $-5\le t\le5$ in its interior. In these coordinates
$S:t\mapsto t+1$ is a dilation with factor $\lambda=\exp(-1/\alpha)$.
When changing $t$ by the formulas $S,A,B,C$, we keep the direction fixed. The map $h$ itself may change both coordinates.

Take increasing piecewise linear homeomorphisms $C,B$ of the line
supported in $(-3,3)$. Require $C(t)=t-1$ near $0$, $C(t)=t$ near $1$,
$B(t)=t-1$ near $1$ and $B(t)=t$ near $-1$. Put $A=(BC)^{-1}$ and define
on a neighborhood of the strip $[0,1]$ in the cylinder
\[
                            g=A\,h\,B\,h^{-1}\,C\,h .
\]
For sufficiently small displacements all compositions are defined.
When $t$ is near zero, the point $h^{-1}Ch(y)$ has $t$-coordinate near $-1$, where $B$ is the identity. Thus $g(y)=ACh(y)=h(y)$, since $AC$ is the identity near zero.
Near $1$, $C$ acts as the identity, $B=S^{-1}$ and $A$ agrees with
$S$ near $0$, so $g=ShS^{-1}$. If $h=\id$, then $g=\id$. A bound $\eta'$
for the displacement of $h$ in the cylinder bounds that of $h^{-1}$
on a smaller compact set as well. Removing the factors $h,h^{-1},h$
successively from left to right gives
\[
 d_\infty(g,\id)\le \Lip(A)(1+\Lip(B)(1+\Lip(C)))\,\eta'.
\]
Choose $0<\rho<1/8$ so that the formulas agree within $2\rho$ of
each endpoint, and then require both $\eta'$ and the last bound to be less than $\rho/2$.

Define a map on the entire cylinder by using $S^l gS^{-l}$ on the strip $[l,l+1]$ for $l\in\Z$.
These formulas agree on overlaps of the strips enlarged by $\rho$ at
both ends. The map is open and injective. Indeed, any two points with
the same image have $t$-coordinates less than $\rho$ apart and are
covered by one enlarged strip. The bounded displacement in $t$ gives
properness. The compact section is a retract of the punctured model. It is therefore locally path connected and has finitely many components.
For small displacements the image meets each corresponding cylinder
component and thus covers the cylinder.

Adjoin the origin as a fixed point and restore $h$ on the outer part of the annulus for $t\le0$. On $0\le t\le\rho$ we have $g=h$, so the outer formula applies up to $t=\rho$.
Before this last change, properness and the bound on the displacement in $t$ give a homeomorphism at the origin.
Injectivity at the new junction follows from the same overlap argument.
On each enlarged inner strip, both Lipschitz bounds follow by conjugating a single fixed formula by a dilation.
If no single formula covers two given points, the width of the overlaps gives $t_2-t_1\ge2\rho$ after relabeling the points if necessary.
Then $R_2\le\lambda^{2\rho}R_1$. Since each $t$-coordinate changes by less than $\rho/2$, the radii of the images differ by at least $(\lambda^{\rho/2}-\lambda^{3\rho/2})R_1$.
Thus both the distance between the points and the distance between their images are comparable to $R_1$.
On the $l$-th inner strip the displacement and the variation with the
parameter are multiplied by $\lambda^l$. The parameter estimate for the inverse
follows as in A.1. These estimates include the origin and give a linear
displacement bound independent of the Lipschitz bounds of $h$.

\subsection*{A.3. Extension across a cell}
\addcontentsline{toc}{subsection}{A.3. Extension across a cell}

Assume the strengthened assertion at smaller depths, with any number
of Euclidean factors. In this subsection $d$ denotes the spatial dimension.
In the space
\[
           (x,u,z)\in\R^d\times\R^j\times C(P)
\]
suppose an open bi-Lipschitz embedding sufficiently close to the identity
is given for $|x|<1$, $|z|<c$ and all $u$, and is the identity for
$|u|\ge a$. We seek a global correction supported in $|x|<1$,
$|u|<b$, $|z|<c$ agreeing with the embedding for sufficiently small
$|x|,|z|$ and \emph{all} $u$. We choose the region of agreement in advance.
If $C(P)=\{o_C\}$, we omit all conditions on $z$.

\emph{Cutoff in the cone direction.}
Choose $a<a_1<a_2<b$ and $0<c_1<c_2<c$. When the cone is nontrivial
apply the induction hypothesis to
\[
                   \R^d\times( C(P)\setminus\{o_C\} )
\]
with extra coordinates $u$. This space is locally a product of
$\R^{d+1}$ with open subsets of $P$. Use a relatively compact open
neighborhood of the band in question away from the axis, so that small
displacements keep the image off the axis. On the compact band
$|x|\le 3/4$, $|z|$ close to $c_1/2$, extend the original embedding
for all $u$ by a correction supported in $|x|<1$,
$c_1/4<|z|<3c_1/4$, $|u|<a_1$. Compose the original embedding on the
left with the inverse correction, extended by the identity. The
resulting map is the identity on the band for all $u$. Hence for
$|x|<2/3$ we can keep it below the middle of the band and set it
equal to the identity above. The resulting map $f$ is close to the
identity, agrees with the original near $z=o_C$, and is the identity
if $|u|\ge a_1$ or $|z|\ge c_1$. The formulas agree in an open band.
Injectivity follows from its fixed width and the small displacement.
For the one-point cone, take $f=h$.

If $d=0$ this gives the desired extension. An open embedding equal to
the identity off a compact set is proper and hence onto by connectedness.

\emph{An immersion for $d>0$.}
For $d\ge2$, a theorem of Sullivan \cite[pp.~544--545, 553--554]{Su} gives a closed connected
hyperbolic $d$-manifold $N$ admitting a smooth immersion into $\R^d$
after the removal of one point. Denote the removed point by $p$. For $d=1$, take a circle and its covering
line, representing the line by an interval with the hyperbolic metric.
Let $\pi:\mathbb B^d\to N$ be the universal covering in the ball model
with $\pi(0)\ne p$. Take local coordinates $v$ centered at $p$ and a
small closed coordinate ball missing $\pi(0)$. Choose $\epsilon>0$ so that
the closed ball $|v|\le4\epsilon$ lies inside this coordinate ball. On the complement of $|v|<\epsilon/4$
we can normalize the immersion $j$ so that
\[
                 |j|<1/2,\qquad j\pi(x)=\gamma x
                  \quad\text{near }0,\qquad 0<\gamma<1/2 .
\]
Translate the origin, normalize the derivative by a linear change,
and replace the map on a small ball by its linear part using a smooth
cutoff. The $C^1$ error can be made arbitrarily small. Finally rescale
using compactness. In the $x$ coordinate we use the Euclidean ball.

Over the complement of $|v|\le\epsilon/3$ lift $f$ in the first
coordinate. If $f(j(w),u,z)=(x',u',z')$, use
\[
           (w,u,z)\longmapsto (j_w^{-1}(x'),u',z'),
\]
where the inverse branch is taken near $w$. Compactness with the indicated
margin gives $r_0,\delta>0$ such that $j$ is injective on $B_{3r_0}(w)$
and the inverse branch takes $|x'-j(w)|<\delta$ into $B_{r_0}(w)$.
The branches agree locally by uniqueness. If two images coincide,
injectivity of $f$ forces equality of the initial triples $(j(w),u,z)$.
The two starting points in $N$ are less than $2r_0$ apart, hence agree.
Openness follows in local coordinates.

\emph{Filling over $p$.}
When $|u|>a_1$ or $|z|>c_1$ extend the lift by the identity over the
missing values of $v$. A moving point cannot enter this region. Indeed,
$|x'|<2/3$ by the displacement bound, so its image in the coordinates
of $f$ would already be a fixed point of $f$, contrary to injectivity.
For $a_1<a_*<a_2$, $c_1<c_*<c_2$ put
\[
             R=\max\{ |v|/\epsilon,\ |u|/a_*,\ |z|/c_*\},
\]
where the maximum is taken over the factors present.
On a sufficiently thin annulus about $R=1$, either $|v|>\epsilon/3$ or one of the inequalities $|u|>a_1$ and $|z|>c_1$ holds in a remaining factor. The map is therefore defined on the entire annulus.
Choose the annulus thin enough to lie in
$|u|<a_2$, $|z|<c_2$ and fill its interior by A.2. The two injective
formulas agree in an open band. For small displacements two points
with a common image would lie in the domain of a single formula.
This gives an open embedding $G$ of $N\times\R^j\times C(P)$ into itself.
It is proper, being the identity outside a compact set, and is onto by
connectedness. The construction sends the identity to the identity
and preserves the joint local estimates. By A.2 and the fixed coordinate
changes $G$ moves points by at most $C\eta$.

\emph{Lifting and compression.}
Lift $G$ to $\mathbb B^d\times\R^j\times C(P)$ in the first coordinate
by $\pi$, choosing the lift with small hyperbolic displacement. Take
the displacement less than a quarter of the injectivity radius of $N$.
The same rule for $G^{-1}$ gives the inverse lift by uniqueness of the
nearby branch. The local estimates in the product of the hyperbolic and
transverse metrics are uniform over all sheets, since the covering is a local
isometry and the region of motion in the base lies in a compact set.
When the parameter varies at a fixed point, both images lie in
one isometric chart over its projection. Write $\widetilde G$ for the
lift.

Let $\varphi(x)=\min(1,2(1-|x|))$. In the ball $|X|<\gamma$ in the
coordinate $X=\gamma x$ use the conjugate
\[
       D(x,u,z)=(\gamma x,\varphi(x)u,\varphi(x)z),\qquad
                    D\,\widetilde G\,D^{-1}.
\]
Set it equal to the identity outside the ball. Near $x=0$ we have
$\varphi=1$ and $j\pi(x)=\gamma x$. In a fixed smaller neighborhood, both the
original points and their images under the lift lie in this coordinate region, away from the filling
over $p$. This gives the required agreement for small $|X|,|z|$ for all
$u$. Since $\varphi\le1$, the transverse support bounds hold.

Write $d_H$ for hyperbolic distance and $d_0$ for the product metric on the Euclidean
and transverse spaces, and set $w=(u,z)$. For $d_H(x,y)\le1$ and bounded
transverse coordinates we have
\[
 d_0(D(x,w),D(y,w'))\asymp
       \varphi(x)\big(d_H(x,y)+d(w,w')\big).
\]
Indeed $|x-y|\asymp\varphi(x)d_H(x,y)$ by the hyperbolic distance formula.
Replacing $\varphi(y)w'$ by $\varphi(x)w'$ introduces an error of at most $C|x-y|$,
controlled by the first coordinate of $D$. Outside a bounded range of
$w$ the lift is the identity. At a point and its image the values of
$\varphi$ are comparable by the bounded hyperbolic displacement.
Applying the comparison on sufficiently small neighborhoods at source
and target gives uniform local bounds in both directions. When only
the parameter varies, we get a factor of at most $C\varphi(x)$. The
joint bound follows by the triangle inequality, also for the inverse.

The displacement is at most $C\eta\varphi(x)$. Since
$\varphi(x)\asymp1-|x|$, both maps extend continuously by the identity
at the boundary of the ball. For a pair straddling this boundary,
the displacement at the interior point is bounded by a constant times
the distance between the points. This proves the upper estimate for
each map across the boundary. Inside the ball uniform local estimates
give global ones by convexity of the Euclidean ball and the length
comparison in \S\,1.1.

\subsection*{A.4. Induction over skeleta and depth}
\addcontentsline{toc}{subsection}{A.4. Induction over skeleta and depth}

We prove the strengthened assertion in $X=\R^m\times C(P)$ assuming it
at all smaller depths. First, omit the requirement that $D$ remain fixed. On the axis
$\R^m\times\{o_C\}$ take a finite union of small closed cubes of one grid,
covering $K\cap\text{axis}$ and lying strictly inside $U_0$. Include all
their faces. Proceed from the vertices to the $m$-dimensional cubes. At each stage
the residual embedding will be the identity over a fixed neighborhood
of the skeleton already treated for all $u$. At each vertex apply A.3 with $d=m$
in a small block.

For an $l$-dimensional face, let $y\in[-1,1]^l$ be the coordinates along it and
$x\in\R^{m-l}$ the remaining Euclidean coordinates. In a thin block
in $x,z$ the residual embedding is the identity over the part
$|y|_\infty\ge1-\epsilon$ of the face. Extend it in $y$ by the identity
beyond the face. This is an open embedding by the fixed margin and
small displacement. Use A.3 with $d=m-l$ and extra coordinates $(u,y)$.
For successive support radii $a_i,a_{i+1}$ in $u$, normalize the extra
coordinates as $(u/a_i,y/(1-\epsilon))$. Choose the support radius of the resulting map so that
\[
                1<\tau<\min\{a_{i+1}/a_i,1/(1-\epsilon)\}.
\]
Omit the first restriction if there are no $u$ coordinates. The middle
parts $|y|_\infty\le\tau(1-\epsilon)$ of the faces are pairwise separated
and disjoint from the lower-dimensional skeleton. Now choose the thicknesses in $x,z$
so that the resulting supports are disjoint and avoid the other faces
of the same dimension and the lower-dimensional skeleton. Rescale these fixed blocks
and apply A.3. Agreement over the whole face, including the band where the map is the identity,
follows from agreement for all extra coordinates in A.3.

The residual embedding is now the identity over a neighborhood of the
closure of some open neighborhood $O$ of $K\cap\text{axis}$.
The compact set $K\setminus O$ is separated from the axis.
In the complement of the axis use the induction hypothesis for this
compact set, keeping $\overline O\setminus\text{axis}$ fixed. Restrict
the domain to a relatively compact neighborhood in the complement so
that small displacement also keeps the image off the axis. Extend the
correction by the identity. In the Euclidean case the entire space is
the axis, so this step and the cone cutoff are vacuous. This proves the
base case as well.

It remains to keep $D$ fixed in the model. Choose open sets $V,W$ with
$K\subset V\Subset W\Subset U_0$. Prescribe the original embedding over
a neighborhood of $K$ and the identity over a neighborhood of
\[
                    (D\cap\overline W)\cup(\overline W\setminus V).
\]
Shrink both neighborhoods so that even the intersection of their
closures lies in $U_0\cap D^+$, where the original embedding is the identity.
For small displacements these formulas give one open embedding. Indeed, by
compactness every sufficiently close pair with one point over each neighborhood
lies entirely over this open region, where both formulas are the identity.
The other mixed pairs have a fixed positive separation. Apply the statement without
the fixed-set condition to the union of the two compact sets in the open domain of
this embedding. Replace the result outside $W$ by the identity. It is
already the identity over a neighborhood of the boundary of $W$. Since the displacement is small, it preserves $W\times\R^j$ in both directions.
It fixes the required neighborhood of $D$. This proves the strengthened
assertion in the model. Locality in A.1 completes the induction on depth.

At the junctions in fixed bands, we use a single formula at a
fixed spatial point to estimate the dependence on the parameter. There are only finitely many residual embeddings.
The infinite repetition in A.2 takes place at decreasing scales, and
the estimates on all sheets in A.3 are obtained on a single compact
set in the base. This proves Lemma~A. \qed

\smallskip\noindent\emph{Use of AI.} The proof presented here grew out of extensive discussions
between the author and ChatGPT (OpenAI). 
I used ChatGPT in preparing this preliminary version of the paper.

\end{document}